\documentclass[11pt]{article}
\usepackage{arxiv}
\usepackage[T1]{fontenc}
\usepackage[utf8]{inputenc}
\usepackage{lmodern}
\usepackage{amsmath,amssymb,amsfonts,amsthm,mathtools,bm}
\usepackage{booktabs,tabularx,array,longtable,multirow}
\usepackage{algorithm,algpseudocode}
\usepackage{enumitem}
\usepackage[table]{xcolor}
\usepackage{hyperref}
\usepackage[most]{tcolorbox}

\definecolor{colMin}{HTML}{DAEAF6}
\definecolor{colProx}{HTML}{D5EDDA}
\definecolor{colFed}{HTML}{FDECC8}
\definecolor{colMM}{HTML}{F8D7DA}
\definecolor{colVI}{HTML}{E8D5F5}
\definecolor{thmblue}{HTML}{DDEAF8}

\tcolorboxenvironment{theorem}{
  colback=thmblue, colframe=blue!40!black,
  boxrule=0.6pt, arc=2pt,
  left=5pt, right=5pt, top=5pt, bottom=5pt,
  before skip=8pt, after skip=8pt,
  breakable,
}
\tcolorboxenvironment{lemma}{
  colback=thmblue, colframe=blue!40!black,
  boxrule=0.6pt, arc=2pt,
  left=5pt, right=5pt, top=5pt, bottom=5pt,
  before skip=8pt, after skip=8pt,
  breakable,
}
\tcolorboxenvironment{proposition}{
  colback=thmblue, colframe=blue!40!black,
  boxrule=0.6pt, arc=2pt,
  left=5pt, right=5pt, top=5pt, bottom=5pt,
  before skip=8pt, after skip=8pt,
  breakable,
}
\usepackage[numbers,sort&compress]{natbib}
\hypersetup{colorlinks=true, linkcolor=blue!45!black, citecolor=blue!45!black, urlcolor=blue!45!black,
  pdftitle={Random Reshuffling: General Analysis \& Improved Rates}, pdfauthor={Konstantinos Emmanouilidis}}
\newtheorem{theorem}{Theorem}[section]
\newtheorem{lemma}[theorem]{Lemma}

\theoremstyle{definition}

\newtheorem{question}{Open problem}
\DeclareMathOperator{\prox}{prox}

\newcommand{\RR}{\textsf{RR}}
\newcommand{\SO}{\textsf{SO}}
\newcommand{\IG}{\textsf{IG}}
\newcommand{\E}{\mathbb{E}}
\newcommand{\R}{\mathbb{R}}
\newcommand{\cO}{\mathcal{O}}
\newcommand{\tO}{\widetilde{\mathcal{O}}}
\newcommand{\tTh}{\widetilde{\Theta}}
\newcommand{\eps}{\varepsilon}
\newcommand{\sigsq}{\sigma_\star^2}
\newcommand{\ip}[2]{\langle #1,#2\rangle}
\newcommand{\UB}{\textsc{ub}}
\newcommand{\LB}{\textsc{lb}}
\newcolumntype{Y}{>{\raggedright\arraybackslash}X}
\newcolumntype{P}[1]{>{\raggedright\arraybackslash}p{#1}}

\title{\vspace{-1em}\bfseries\LARGE Random Reshuffling: General Analysis \\ \& Improved Rates}
\author{Konstantinos Emmanouilidis\\[0.15em]
\normalsize University of Pennsylvania\\[0.4em]
\small A state-of-the-art survey}
\date{}
\begin{document}
\maketitle
\vspace{-1em}
\begin{abstract}
Random reshuffling (RR) is a widely used sampling strategy in finite-sum optimization whose convergence behavior differs fundamentally from that of independent stochastic gradient methods. This survey develops a unified view of the modern theory of RR across smooth convex and nonconvex minimization, nonsmooth and proximal composite optimization, decentralized and federated learning, finite-sum saddle-point problems, and variational inequalities. We distinguish the relevant notions of complexity (component updates versus epochs), output rules (last iterate, averages, and residuals), noise assumptions, and regularity conditions, and place landmark asymptotic results alongside recent finite-time guarantees and lower bounds. We conclude with a research agenda on tight stochastic dynamics, composite problems, communication efficiency, and general monotone and non-monotone operators.
\end{abstract}
\tableofcontents
\clearpage

\section{Introduction}
\label{sec:introduction}

\begin{flushright}
\begin{minipage}{0.70\textwidth}\raggedleft
\itshape The fairest order in the world is a heap of random sweepings.\\
\upshape\footnotesize --- Heraclitus, Fr.~124 (DK)
\end{minipage}
\end{flushright}
\vspace{0.8em}

There is an algorithm that we analyze and there is an algorithm that we run, and for the better part of two decades these were not the same algorithm. The one we analyze draws stochastic gradients independently, with replacement, from the empirical distribution. It is the obedient descendant of Robbins and Monro \citep{robbins1951stochastic}: it comes with martingales, with unbiasedness, and with a proof technique so standard that it fits in a paragraph. The one we run does something different. It permutes the dataset, sweeps through it once, permutes again, and repeats.\footnote{In every major deep-learning framework this is not merely the common choice but the default one; the practitioner who wants with-replacement sampling must ask for it explicitly.} This second algorithm is biased and correlated within each pass, and it was for a long time regarded as an implementation detail---a concession to memory locality and the convenience of the data loader, not an object of theory. That it is also, empirically, the \emph{faster} of the two has been folklore for as long as anyone has bothered to compare them.

This survey is about the mathematics that has grown up around that folklore, and about the sharp questions it must answer: \emph{how much} faster, \emph{when}, and \emph{can one do better still}?

\paragraph{The object of study.}
Consider the finite-sum problem
\begin{equation}\label{eq:erm}
\min_{x\in\R^d} f(x),\qquad f(x):=\frac{1}{n}\sum_{i=1}^n f_i(x),
\end{equation}
the workhorse formulation of empirical risk minimization. \emph{Random reshuffling} (\RR) works as follows: at the beginning of each epoch $k$ it draws a uniformly random permutation $\pi_k$ of $[n]$ and performs $n$ updates, $x_{k,i+1}=x_{k,i}-\eta\nabla f_{\pi_k(i+1)}(x_{k,i})$. It then draws a fresh permutation and starts again. Two deterministic relatives will appear alongside it: \emph{shuffle once} (\SO), which draws a single permutation and reuses it forever, and \emph{incremental gradient} (\IG), which fixes the component order in advance.

\paragraph{Why it works at all.}
The compensation is easiest understood by looking at a whole epoch rather than at its individual steps. Summing the $n$ inner updates gives the exact identity
\[
x_{k+1}=x_k-n\eta\,\nabla f(x_k)-\eta\sum_{i=0}^{n-1}\bigl[\nabla f_{\pi_k(i+1)}(x_{k,i})-\nabla f_{\pi_k(i+1)}(x_k)\bigr].
\]
The first two terms form one full-gradient step of size $n\eta$. The last term depends only on how far the iterate moves during the epoch. Since a permutation uses every component exactly once, the component gradients at $x_k$ add up to the full gradient, and no sampling error is left; the remaining error comes from the motion of the iterate and is of second order in the stepsize. In other words, sampling without replacement remembers which components it has already used, and this removes the leading part of the noise. For this reason, the noise floor of \RR{} scales as $\eta^2n\sigsq$, whereas that of SGD scales as $\eta\sigsq$, and after enough epochs the rate $\cO(1/(nK))$ can improve to $\tO(1/(nK^2))$.

\paragraph{Beyond minimization.}
The cancellation works whether or not the sampled operator is a gradient. This is why the theory has been extended to more general problems, and why each extension has met a new obstacle that is unrelated to sampling.

\emph{Composite problems.} In $f+\psi$ minimization the natural method takes one proximal step per epoch, but the gradient and proximal stages do not commute. A splitting bias of order $\|\nabla f(x^\dagger)\|^2/K^2$ appears, and no amount of randomization removes it \citep{mishchenko2022prox,li2026prefix}.

\emph{Federated learning.} The permutations are local while the heterogeneity is global. Reshuffling improves one error term but leaves client drift untouched \citep{yun2022minibatch,horvath2023fedshuffle}.

\emph{Saddle-point problems and variational inequalities.} The underlying dynamics may rotate rather than descend. A perfect sampling scheme cannot stabilize a method that diverges even with exact gradients \citep{das2022sampling,emmanouilidis2024seg,chae2024segffa}.

In each case the question is not whether reshuffling helps, but \emph{which} of the several error terms it can improve.

\paragraph{A brief chronology.}
The theory developed in three waves. The first consisted of asymptotic and special-case analyses \citep{recht2012noncomm,gurbuzbalaban2021why,shamir2016without}, followed by finite-time rates for quadratic and strongly convex problems \citep{haochen2019random,nagaraj2019sgd,rajput2020closing,ahn2020sgd,mishchenko2020random,nguyen2021unified} and the lower bounds that delimited them \citep{safran2020how,rajput2020closing,safran2021only,cha2023lower}. The second wave extended the analysis to proximal and federated methods \citep{mishchenko2022prox,yun2022minibatch}, min--max problems \citep{das2022sampling,cho2023sgda}, and variational inequalities \citep{emmanouilidis2024seg,chae2024segffa}. The third wave, still in progress, has settled several long-standing questions in minimization: last-iterate guarantees \citep{liu2024last,cai2025forgetting,liu2025nonsmooth}; component stepsizes of order $1/L$ rather than $1/(nL)$ \citep{liu2026dominates,chen2026largesteps,liuguohan2026shadow,liu2026rrconvex}; the small-epoch regime \citep{kim2026phase}; and sharp rates without component convexity \citep{li2026prefix}.

\paragraph{Our contributions.}
This article is a state-of-the-art survey of random reshuffling, organized around matched pairs of bounds. Concretely:
\begin{enumerate}[label=\textup{(\roman*)},leftmargin=2.2em,itemsep=3pt]
\item \emph{Upper and lower bounds side by side.} For each setting and function class we give the best known rate for \RR-type methods \emph{and} the best known lower bound. We state whether they match, in which parameters, and what remains.
\item \emph{Five settings.} Finite-sum minimization (quadratic, strongly convex, Polyak--\L{}ojasiewicz, convex smooth, convex nonsmooth, nonconvex), proximal and composite problems, federated and distributed optimization, min--max problems, and variational inequalities.
\item \emph{A consolidated account of the lower bounds.} Section~\ref{sec:lower} gathers every lower bound in the survey into one table, together with the method, stepsize family, and output rule for which it is proved.
\item \emph{An explicit inventory of the gaps.} Section~\ref{sec:open} converts the unmatched entries into precise open problems.
\end{enumerate}

\paragraph{Organization.}
Table~\ref{tab:master} is a compact summary and may be read on its own. Section~\ref{sec:prelim} fixes the sampling schemes and isolates the cancellation mechanism. Sections~\ref{sec:min}--\ref{sec:vi} give the theorem statements behind each row: minimization, proximal and composite problems, federated and distributed optimization, min--max problems, and variational inequalities. Section~\ref{sec:lower} consolidates the lower bounds and draws the three structural conclusions they share. Section~\ref{sec:open} lists the open problems.

\subsection{Notation and reading conventions}
\label{sec:notation}

\paragraph{Conventions.}
Throughout, $n$ is the number of components, $K$ the number of epochs, and $T=nK$ the total number of component-gradient evaluations. Rates are written in $(n,K)$. For comparison, the with-replacement SGD benchmark after the same budget is $\cO(1/(nK))$ under strong convexity and $\cO(1/\sqrt{nK})$ under convexity. The component stepsize is $\eta$, so one epoch has nominal stepsize $n\eta$. We write $L$ for the smoothness constant of the components ($\widehat L=\max_iL_i$ and $\overline L=\frac1n\sum_iL_i$ when a source distinguishes them), $\mu$ for the strong convexity, PL, or strong monotonicity constant, and $\kappa=L/\mu$. We set $D=\|x_0-x_\star\|$ and $\Delta=f(x_0)-f_{\inf}$. The symbols $\tO$, $\widetilde\Omega$ and $\tTh$ hide polylogarithmic factors in $n$ and $K$.

\paragraph{Noise parameters.}
Different sources measure component heterogeneity differently, and the choice matters when comparing upper and lower bounds. We use three parameters:
\begin{align*}
\sigsq&=\frac1n\sum_{i=1}^n\|\nabla f_i(x_\star)\|^2 &&\text{(variance at the solution),}\\
\nu&:\ \|\nabla f_i(x)-\nabla f(x)\|\le\nu\ \ \forall x,i &&\text{(uniform deviation bound),}\\
G&:\ \|\nabla f_i(x)\|\le G \text{ on the relevant set} &&\text{(bounded gradients).}
\end{align*}
Since $\sigsq\le\nu^2$ when $\nabla f(x_\star)=0$, an upper bound in $\sigsq$ is stronger than one in $\nu^2$, and a lower bound proved for deviation $\nu$ applies to the class with $\sigsq\le\nu^2$. When we call a pair of bounds ``matching,'' the upper bound uses a parameter no larger than the one used in the lower bound.

\paragraph{How to read the rates.}
Every rate is tied to four things: the function class, the stepsize range, the output (last iterate, average, tail average, or best iterate), and the metric (squared distance, objective gap, squared gradient norm, or operator residual). Most upper bounds take the form ``exponential term $+$ polynomial term.'' The polynomial term dominates only after an epoch threshold, typically $K\gtrsim\kappa$ or $K\gtrsim\kappa^2$. We list this threshold because the lower bounds show it is not an artifact (Section~\ref{sec:sc}).

A final point, repeated because it is the most common misreading in this literature: all lower bounds in this survey are \emph{algorithm-specific}. They hold for a stated method with a stated family of stepsizes---usually constant---on an explicitly constructed instance. They say nothing about arbitrary first-order methods, nor about the same method with a different stepsize schedule.
\clearpage
{\footnotesize
\setlength{\tabcolsep}{4pt}
\setlength{\LTcapwidth}{\textwidth}
\begin{longtable}{@{}P{1.22in}P{2.26in}P{1.80in}P{0.88in}@{}}
\caption{State of the art for random reshuffling: best known upper bound (\UB) and lower bound (\LB) per setting and function class. Rates are in $n$ (components) and $K$ (epochs); exponentially decaying terms are omitted and the epoch threshold after which the displayed term dominates is given in brackets. Metric: objective gap unless marked $\|\cdot\|^2$ (squared distance), $\|\nabla\|^2$ (squared gradient norm) or $\|F\|^2$ (squared operator residual). Details and constants are in the section indicated. Rows are shaded by setting: \textcolor{blue!45!black}{minimization}, \textcolor{green!45!black}{proximal}, \textcolor{yellow!55!black}{federated}, \textcolor{red!40!black}{min--max}, \textcolor{purple!45!black}{VI}.}\label{tab:master}\\
\toprule
Function class & Best upper bound & Best lower bound & Status\\
\midrule
\endfirsthead
\multicolumn{4}{@{}l}{\emph{Table~\ref{tab:master}, continued}}\\
\toprule
Function class & Best upper bound & Best lower bound & Status\\
\midrule
\endhead
\bottomrule
\endfoot
\multicolumn{4}{@{}l}{\textbf{Minimization} (Section~\ref{sec:min})}\\
\addlinespace[2pt]
\rowcolor{colMin}
Strongly convex quadratic &
$\tO\bigl(\frac{1}{(nK)^2}+\frac{1}{nK^3}\bigr)$ for all $K$ \citep{ahn2020sgd}; with $\kappa$: $\tO\bigl(\frac{G^2}{\mu nK}\min\{1,\frac{\kappa}{nK}+\frac{\kappa^2}{K^2}\}\bigr)$ for commuting components \citep{safran2021only} &
$\Omega\bigl(\frac{1}{(nK)^2}+\frac{1}{nK^3}\bigr)$ \citep{safran2020how}; $\Omega\bigl(\frac{G^2}{\mu nK}\min\{1,\frac{\kappa}{nK}+\frac{\kappa^2}{K^2}\}\bigr)$ \citep{safran2021only} &
Tight (incl.\ $\kappa$ in the commuting case)\\
\rowcolor{colMin}
Strongly convex $f$, Lipschitz Hessian; components smooth, possibly nonconvex &
$\tO\bigl(\frac{1}{(nK)^2}+\frac{1}{nK^3}\bigr)$ [$K\gtrsim\kappa^2$], last iterate, $\|\cdot\|^2$ \citep{li2026prefix} &
$\Omega\bigl(\frac{1}{(nK)^2}+\frac{1}{nK^3}\bigr)$ \citep{safran2020how} &
Tight in $(n,K)$; $\kappa$ open\\
\rowcolor{colMin}
Strongly convex $f$, convex smooth components &
$\tO\bigl(\frac{L\sigsq}{\mu^2nK^2}\bigr)$ [$K\gtrsim\kappa$], last iterate \citep{liu2024last}; SGD-type rate for $K\lesssim\kappa$ \citep{kim2026phase} &
$\Omega\bigl(\frac{L\nu^2}{\mu^2nK^2}\bigr)$ for $K\gtrsim\kappa$; $\Omega\bigl(\frac{\nu^2}{\mu nK}\bigr)$ for $K\lesssim\kappa$ \citep{cha2023lower} &
Tight up to logs in both regimes\\
\rowcolor{colMin}
PL (or strongly convex) $f$, nonconvex smooth components &
$\tO\bigl(\frac{L^2G^2}{\mu^3nK^2}\bigr)$ [$K\gtrsim\kappa$] \citep{ahn2020sgd} &
$\Omega\bigl(\frac{L\nu^2}{\mu^2nK^2}\bigr)$ (inherited) \citep{cha2023lower} &
Tight in $(n,K)$; gap $\kappa$\\
\rowcolor{colMin}
Convex, smooth &
$\cO\bigl(\frac{\widehat LD^2}{nK}+\min\bigl\{\frac{\sigma_\star D}{\sqrt{nK}},\bigl(\frac{\overline L\sigsq D^4}{nK^2}\bigr)^{1/3}\bigr\}\bigr)$, any $\eta\le\frac{1}{6\widehat L}$, average \citep{liu2026dominates}; same up to logs for the last iterate \citep{chen2026largesteps} &
$\Omega\bigl(\bigl(\frac{L\nu^2D^4}{nK^2}\bigr)^{1/3}\bigr)$ for $\eta\lesssim\frac1{nL}$, large $K$ \citep{cha2023lower}; further \LB s in \citep{liu2026rrconvex} &
Tight for large $K$; near-sharp in general\\
\rowcolor{colMin}
Convex, $G$-Lipschitz (nonsmooth) &
$\tO\bigl(\frac{GD}{n^{1/4}K^{3/4}}\bigr)$, suffix average \citep{liu2025nonsmooth} &
$\Omega\bigl(\frac{GD}{n^{1/4}K^{3/4}}\bigr)$, any suffix average \citep{koren2022benign} &
Tight up to logs (suffix avg.)\\
\rowcolor{colMin}
Nonconvex, smooth &
$\cO\bigl(\frac{L\Delta}{K}+\frac{(LB\Delta)^{2/3}}{n^{1/3}K^{2/3}}\bigr)$, $\|\nabla\|^2$, best iterate \citep{mishchenko2020random,nguyen2021unified} &
None specific to \RR &
Open\\
\addlinespace[4pt]
\multicolumn{4}{@{}l}{\textbf{Proximal / composite} $f+\psi$, one prox per epoch (Section~\ref{sec:prox}); $\beta_\star=\|\nabla f(x^\dagger)\|$}\\
\addlinespace[2pt]
\rowcolor{colProx}
Strongly convex $f$ (H\"older Hessian), convex $\psi$ &
$\tO\bigl(\frac{\beta_\star^2}{K^2}+\frac{1}{(nK)^2}+\frac{1}{nK^3}\bigr)$ [$K\gtrsim\kappa^2$], $\|\cdot\|^2$ \citep{li2026prefix} &
$\Omega\bigl(\frac{\beta_\star^2}{K^2}+\frac{1}{(nK)^2}+\frac{1}{nK^3}\bigr)$ \citep{li2026prefix} &
Tight in $(n,K,\beta_\star)$\\
\rowcolor{colProx}
Strongly convex, convex smooth components &
$\tO\bigl(\frac{L(\sigsq+n\beta_\star^2)}{\mu^2nK^2}\bigr)$, last iterate \citep{liu2024last}; also \citep{mishchenko2022prox} &
$\Omega\bigl(\frac{\beta_\star^2}{\mu^2K^2}\bigr)$ ($\|\cdot\|^2$) \citep{li2026prefix} plus the $\psi=0$ bound &
Tight in $(n,K)$\\
\rowcolor{colProx}
Convex, smooth $f_i$ &
$\tO\bigl(\frac{L^{1/3}(\sigsq+n\beta_\star^2)^{1/3}D^{4/3}}{n^{1/3}K^{2/3}}\bigr)$, last iterate \citep{liu2024last} &
$\psi=0$ bound only \citep{cha2023lower} &
$\beta_\star$ term open\\
\rowcolor{colProx}
Nonconvex $f_i$, nonsmooth $\psi$ (normal map) &
$\cO\bigl(n^{-1/3}K^{-2/3}\bigr)$ stationarity \citep{qiu2025normal} &
None &
Open\\
\addlinespace[4pt]
\multicolumn{4}{@{}l}{\textbf{Federated / distributed}: $M$ clients, $N$ local components, sync every $B$ steps (Section~\ref{sec:fed})}\\
\addlinespace[2pt]
\rowcolor{colFed}
PL, minibatch \RR &
$\tO\bigl(\frac{L^2}{\mu^3}\frac{\nu^2}{MNK^2}\bigr)$ [$K\gtrsim\kappa$] \citep{yun2022minibatch} &
$\Omega\bigl(\frac{\nu^2}{\mu MNK^2}\bigr)$ for $K\gtrsim\kappa$; $\Omega\bigl(\frac{\nu^2}{\mu MNK}\bigr)$ for $K\lesssim\kappa$ \citep{yun2022minibatch} &
Tight up to $\kappa^2$\\
\rowcolor{colFed}
PL, local \RR{} (heterogeneity $\tau$) &
$\tO\bigl(\frac{L^2}{\mu^3}\bigl(\frac{\nu^2}{MNK^2}+\frac{\nu^2B}{N^2K^2}+\frac{\tau^2B^2}{N^2K^2}\bigr)\bigr)$ \citep{yun2022minibatch} &
$\Omega\bigl(\frac{1}{\mu}\bigl(\frac{\nu^2}{MNK^2}+\frac{\nu^2B}{N^2K^2}+\frac{\tau^2B^2}{N^2K^2}\bigr)\bigr)$ \citep{yun2022minibatch} &
Tight up to $\kappa^2$\\
\rowcolor{colFed}
Strongly convex, FedRR (one local epoch per round) &
$\tO\bigl(\frac{L}{\mu^3K^2}\cdot\frac1M\sum_m\bigl(\|\nabla f_m(x_\star)\|^2+\frac{\sigma_{m,\star}^2}{N}\bigr)\bigr)$, $\|\cdot\|^2$ \citep{mishchenko2022prox} &
None for this protocol &
Open\\
\rowcolor{colFed}
Nonconvex, federated &
Rates for server-stepsize, compressed and clipped variants \citep{malinovsky2022server,sadiev2024compress,horvath2023fedshuffle} &
None &
Open\\
\addlinespace[4pt]
\multicolumn{4}{@{}l}{\textbf{Min--max} (Section~\ref{sec:minmax})}\\
\addlinespace[2pt]
\rowcolor{colMM}
Strongly convex--strongly concave &
GDA-\RR, PPM-\RR: $\tO\bigl(\frac{\kappa^2\sigsq}{\mu^2nK^2}\bigr)$ [$K\gtrsim\kappa^2$], $\|\cdot\|^2$ \citep{das2022sampling}; SEG-FFA: $\tO\bigl(\frac{1}{nK^4}\bigr)$ under Lipschitz Hessians \citep{chae2024segffa} &
GDA-\RR: $\Omega\bigl(\frac{1}{nK^2}\bigr)$ (from minimization); GDA-\RR/SEG-\RR{} with Lipschitz Hessians: $\Omega\bigl(\frac{L\sigma^2}{\mu^3nK^3}\bigr)$ \citep{chae2024segffa} &
Tight in $(n,K)$ for GDA-\RR; none for SEG-FFA\\
\rowcolor{colMM}
Two-sided PL &
AGDA-\RR: $\tO\bigl(\frac{1}{nK^2}\bigr)$ [$K\gtrsim\kappa^3$] \citep{das2022sampling} &
$\Omega\bigl(\frac{1}{nK^2}\bigr)$ (from minimization) &
Tight in $(n,K)$\\
\rowcolor{colMM}
Nonconvex--PL &
SGDA-\RR: $\cO\bigl(\frac{rL V_0}{K}+r\bigl(\frac{L^2BV_0^2}{nK^2}\bigr)^{1/3}\bigr)$, $\|\nabla\Phi\|^2$, $r\gtrsim\kappa_2^2$ \citep{cho2023sgda} &
None specific to \RR &
Open\\
\addlinespace[4pt]
\multicolumn{4}{@{}l}{\textbf{Variational inequalities} (Section~\ref{sec:vi})}\\
\addlinespace[2pt]
\rowcolor{colVI}
Strongly monotone &
SEG-\RR: $\tO\bigl(\frac{1}{nK^2}\bigr)$ [$K\gtrsim\kappa^2$], $\|\cdot\|^2$ \citep{emmanouilidis2024seg}; SEG-FFA: $\tO\bigl(\frac{1}{nK^4}\bigr)$ \citep{chae2024segffa} &
SEG-\RR: $\Omega\bigl(\frac{L\sigma^2}{\mu^3nK^3}\bigr)$ for $K>\kappa$, $\Omega\bigl(\frac{\sigma^2}{L\mu nK}\bigr)$ for $K\le\kappa$ \citep{chae2024segffa} &
Gap $K$ for SEG-\RR\\
\rowcolor{colVI}
Affine, monotone components &
SEG-\RR: $\tO\bigl(\frac{1}{nK^2}\bigr)$, distance to solution set \citep{emmanouilidis2024seg} &
None &
Open\\
\rowcolor{colVI}
Monotone &
SEG-FFA: $\tO\bigl(K^{-1/3}\bigr)$, $\|F\|^2$, best iterate \citep{chae2024segffa}; by regularization, $\tO\bigl(n+\frac{L}{\eps}+\frac{n^2}{\eps^3}\bigr)$ oracle calls \citep{medyakov2025vi} &
Same-sample SEG, SEG-\RR{} and SEG-FF diverge on a monotone instance with non-monotone components: $\Omega(1)$ \citep{chae2024segffa} &
Anchoring needed; no gain from $n$ shown\\
\rowcolor{colVI}
Quasi-strongly monotone, constant step $\gamma$ &
SGD-\RR: MSE $\cO(\gamma^2)$, bias $\cO(\gamma)$; with Richardson--Romberg extrapolation bias $\cO(\gamma^3)$ \citep{emmanouilidis2026extrap} &
None &
Open\\
\end{longtable}}

\newpage
\section{Preliminaries}
\label{sec:prelim}
\subsection{Sampling schemes}
Write $x_{k,0}=x_k$ for the iterate at the start of epoch $k$. \RR{} draws a uniform permutation $\pi_k$ of $[n]$, independently across epochs, and runs
\begin{equation}\label{eq:rr}
 x_{k,i+1}=x_{k,i}-\eta_k\nabla f_{\pi_k(i+1)}(x_{k,i}),\quad i=0,\ldots,n-1,
 \qquad x_{k+1}=x_{k,n}.
\end{equation}
\emph{Shuffle once} (\SO) draws one permutation and reuses it; \emph{incremental gradient} (\IG) uses a fixed order. Several results below hold for \SO{} or for arbitrary permutations as well, and we say so where it matters. Two further permutation schemes appear in the lower-bound literature: \emph{flip-flop}, which follows each permutation by its reverse \citep{rajput2022permutation}, and \emph{GraB}, which constructs permutations greedily from observed gradients \citep{lu2022grab}.

\subsection{The cancellation mechanism}
Let $a_1,\dots,a_n\in\R^d$ with $\sum_ia_i=0$, let $V=\frac1n\sum_i\|a_i\|^2$ and $S_j=\sum_{i\le j}a_{\pi(i)}$ for a uniform permutation $\pi$.
\begin{lemma}[Permutation-prefix identity]\label{lem:prefix}
For $n\ge2$ and $0\le j\le n$,
$\displaystyle \E\|S_j\|^2=\frac{j(n-j)}{n-1}\,V$, and hence $\displaystyle\sum_{j=0}^{n-1}\E\|S_j\|^2=\frac{n(n+1)}{6}\,V$.
\end{lemma}
\begin{proof}
For $p\neq q$, exchangeability and $\sum_ia_i=0$ give $\E\ip{a_{\pi(p)}}{a_{\pi(q)}}=-V/(n-1)$, while $\E\|a_{\pi(p)}\|^2=V$. Hence $\E\|S_j\|^2=jV-j(j-1)V/(n-1)$. Summing over $j$ gives the second claim.
\end{proof}
With independent sampling the prefix variance would be $jV$ and would not return to zero at $j=n$. Summing the inner updates of \eqref{eq:rr} gives the exact identity
\begin{equation}\label{eq:epochidentity}
 x_{k+1}=x_k-n\eta_k\nabla f(x_k)-\eta_k\sum_{i=0}^{n-1}\bigl[\nabla f_{\pi_k(i+1)}(x_{k,i})-\nabla f_{\pi_k(i+1)}(x_k)\bigr],
\end{equation}
that is, one full-gradient step of size $n\eta_k$ plus a perturbation caused only by the motion of the iterate within the epoch. Under $L$-smoothness the perturbation is controlled by $\eta_kL\sum_i\|x_{k,i}-x_k\|$, and Lemma~\ref{lem:prefix} bounds the within-epoch drift at order $\eta_k^2n^2V$ in total rather than $\eta_k^2n^3V$. This is why the stochastic term in \RR{} bounds is of order $\eta^2n\sigsq$ where SGD has $\eta\sigsq$, and why \RR{} needs $\eta\lesssim 1/(nL)$ for this term to be the smaller of the two, while for larger stepsizes the two regimes are interpolated by $\sigsq\min\{\eta,\eta^2nL\}$ (Section~\ref{sec:convex}).

\section{Finite-sum minimization}
\label{sec:min}

\subsection{Strongly convex objectives}
\label{sec:sc}
Let $f$ be $\mu$-strongly convex with minimizer $x_\star$ and let every $f_i$ be $L$-smooth. With-replacement SGD attains $\Theta(\sigsq/(\mu^2nK))$ in squared distance. What \RR{} achieves depends on three further properties: whether the components are convex, whether the Hessian is Lipschitz (or the problem quadratic), and whether $K$ exceeds $\kappa$. Table~\ref{tab:sc} lists the upper bounds and Table~\ref{tab:sc-lb} the lower bounds.

\begin{table}[t]
\centering\footnotesize
\caption{Upper bounds for \RR{} on smooth strongly convex finite sums. ``Thr.''\ is the epoch threshold after which the displayed polynomial term dominates. Metric: $d^2=\E\|x_K-x_\star\|^2$, $f=\E[f(x_K)-f_\star]$.}\label{tab:sc}
\begin{tabularx}{\textwidth}{@{}P{1.3in}P{1.45in}P{1.72in}P{0.6in}Y@{}}
\toprule
Source & Components / extra assumptions & Rate & Thr. & Output, metric\\
\midrule
\citet{mishchenko2020random}, Thm.~1 & $f_i$ $\mu$-strongly convex & $\tO\bigl(\frac{L\sigsq}{\mu^3nK^2}\bigr)$ & $\kappa/n$ & last, $d^2$\\
\citet{mishchenko2020random}, Thm.~2 & $f_i$ convex & $\tO\bigl(\frac{L\sigsq}{\mu^3nK^2}\bigr)$ & $\kappa$ & last, $d^2$\\
\citet{liu2024last}, Thm.~4.6 & $f_i$ convex & $\tO\bigl(\frac{L\sigsq}{\mu^2nK^2}\bigr)$ & $\kappa$ & last, $f$\\
\citet{cha2023lower}, Prop.~3.4 & $f_i$ convex & $\tO\bigl(\frac{L\nu^2}{\mu^2nK^2}\bigr)$ & $\kappa$ & tail avg., $f$\\
\citet{kim2026phase} & $f_i$ convex, constant $\eta$ & SGD-type scaling for $K\lesssim\kappa$ & none & last, $d^2$\\
\citet{ahn2020sgd}, Thm.~1 & $f$ PL; $f_i$ nonconvex; bounded gradients $G$ & $\tO\bigl(\frac{L^2G^2}{\mu^3nK^2}\bigr)$ & $\kappa$ & best/last, $f$\\
\citet{li2026prefix}, Cor.~3.7 & $f_i$ nonconvex & $\tO\bigl(\frac{L^2G^2}{\mu^4nK^2}\bigr)$ & $\kappa^2$ & last, $d^2$\\
\citet{ahn2020sgd}, Thm.~3 & $f_i$ convex, bounded iterates, decreasing $\eta$ & $\cO\bigl(\frac{\kappa^4}{nK^2}\bigr)$ (normalized) & none & last, $f$\\
\midrule
\citet{haochen2019random} & $f_i$ convex, Lipschitz Hessians & $\tO\bigl(\frac{1}{(nK)^2}+\frac{1}{K^3}\bigr)$ & $\kappa^2$ & last, $f$\\
\citet{rajput2020closing} & $f$ quadratic, $f_i$ convex & $\tO\bigl(\frac{1}{(nK)^2}+\frac{1}{nK^3}\bigr)$ & $\kappa^2$ & last, $f$\\
\citet{ahn2020sgd}, Thm.~2 & $f$, $f_i$ quadratic; $f_i$ nonconvex & $\tO\bigl(\frac{\kappa^4}{(nK)^2}+\frac{\kappa^4}{nK^3}\bigr)$ (normalized) & $\kappa\vee\frac{\kappa^{3/2}}{\sqrt n}$ & last, $f$\\
\citet{ahn2020sgd}, Thm.~4 & $f$ quadratic, $f_i$ convex, decreasing $\eta$ & $\cO\bigl(\frac{\kappa^4}{(nK)^2}+\frac{\kappa^6}{nK^3}\bigr)$ (normalized) & none & last, $f$\\
\citet{safran2021only}, Thm.~4 & commuting quadratics & $\tO\bigl(\frac{G^2}{\mu nK}\min\bigl\{1,\frac{\kappa}{nK}+\frac{\kappa^2}{K^2}\bigr\}\bigr)$ & none & last, $f$\\
\citet{li2026prefix}, Cor.~3.5, 5.5 & $f_i$ nonconvex; $\nabla^2f$ Lipschitz, or $\nu$-H\"older with $\nu\ge\frac12$ & $\tO\bigl(\frac{L^2G^2}{\mu^4}\bigl[\frac{1}{(nK)^2}+\frac{1}{nK^3}\bigr]\bigr)$ & $\kappa^2$ & last, $d^2$\\
\bottomrule
\end{tabularx}
\end{table}

\paragraph{Smooth components, no second-order structure.}
The basic epoch-level results are the following.
\begin{theorem}[\citet{mishchenko2020random}, Theorems~1 and 2]\label{thm:mish-sc}
Let every $f_i$ be convex and $L$-smooth and let $f$ be $\mu$-strongly convex. \RR{} and \SO{} with constant stepsize satisfy:
\begin{enumerate}[label=\textup{(\alph*)},leftmargin=2em,itemsep=2pt]
\item if every $f_i$ is $\mu$-strongly convex and $\eta\le1/L$,
$\ \E\|x_K-x_\star\|^2\le(1-\eta\mu)^{nK}D^2+\dfrac{\eta^2Ln\sigsq}{2\mu}$;
\item if $\eta\le1/(\sqrt2Ln)$,
$\ \E\|x_K-x_\star\|^2\le\Bigl(1-\dfrac{\eta\mu n}{2}\Bigr)^{K}D^2+\eta^2\kappa n\sigsq$.
\end{enumerate}
\end{theorem}
With $\eta\asymp\log(nK)/(\mu nK)$ both parts give $\tO(L\sigsq/(\mu^3nK^2))$: part (a) needs only $K\gtrsim\kappa/n$ epochs, part (b) needs $K\gtrsim\kappa$. Passing to the objective gap by smoothness costs a factor $L$, giving $\tO(L^2\sigsq/(\mu^3nK^2))$. \citet{liu2024last} bound the objective gap of the last iterate directly and remove one factor of $\kappa$: $\tO(L\sigsq/(\mu^2nK^2))$ for \RR{} and \SO, and $\tO(L\sigsq/(\mu^2K^2))$ for any permutation. Their bound also covers a composite term (Section~\ref{sec:prox}). The same rate for the tail average was obtained earlier by \citet{cha2023lower}.

Component convexity is not needed for the $1/(nK^2)$ rate. \citet{ahn2020sgd} prove it for PL objectives with nonconvex components under bounded gradients, and \citet{li2026prefix} proves, for a strongly convex average of $L$-smooth components and any constant stepsize with $n\eta\le\mu/(32L^2)$,
\begin{equation}\label{eq:li-smooth}
\E\|x_K-x_\star\|^2\le e^{-\mu\eta nK/2}D_0^2+\frac{16L^2G_0^2}{\mu^2}\,n\eta^2+\frac{4L^2G_0^2}{\mu}\,n^2\eta^3,
\end{equation}
where $G_\star=\max_i\|\nabla f_i(x_\star)\|$, $D_0=\max\{D,G_\star/(2L)\}$ and $G_0=G_\star+2LD_0$. Both results pay for the missing convexity in the conditioning: the threshold in \eqref{eq:li-smooth} is $K\gtrsim\kappa^2$ and the constant is $L^2/\mu^4$.

\paragraph{Lipschitz Hessians and quadratics.}
When the objective is quadratic, the leading term improves from $1/(nK^2)$ to $1/(nK)^2+1/(nK^3)$. This was shown asymptotically by \citet{gurbuzbalaban2021why}, with a weaker second term by \citet{haochen2019random}, and with the sharp second term by \citet{rajput2020closing} and \citet{ahn2020sgd}; the latter remove component convexity and, with a decreasing stepsize, the epoch threshold. \citet{li2026prefix} obtains the same rate assuming only that the Hessian of the \emph{average} is Lipschitz.
\begin{theorem}[\citet{li2026prefix}, Theorem~3.4 and Corollary~3.5]\label{thm:li-hess}
Let each $f_i$ be $L$-smooth, $f$ be $\mu$-strongly convex, and $\nabla^2f$ be $\rho$-Lipschitz. For constant $\eta$ with $n\eta\le\mu/(32L^2)$ and all $K\ge1$,
\[
\E\|x_K-x_\star\|^2\le e^{-\mu\eta nK/2}D_0^2+\frac{64L^2G_0^2}{\mu^2}\eta^2+\frac{6L^2G_0^2}{\mu}n^2\eta^3+\frac{8\rho^2G_0^4}{9\mu^2}n^2\eta^4 .
\]
With $\eta=4\log(nK)/(\mu nK)$ and $K\ge128\kappa^2\log(nK)$ the bound is $\tO\bigl((nK)^{-2}+(nK^3)^{-1}\bigr)$.
\end{theorem}
A $\nu$-H\"older Hessian adds a term of order $n^{1+\nu}\eta^{2+2\nu}$, which is of lower order when $\nu\ge1/2$ \citep[Cor.~5.5]{li2026prefix}. For convex components with a decreasing stepsize the same source removes the epoch threshold \citep[Thm.~5.8]{li2026prefix}.

\paragraph{The small-epoch regime.}
All polynomial rates above require $K\gtrsim\kappa$. \citet{safran2021only} showed that this is necessary: for commuting quadratics the rate is
\[
\tTh\Bigl(\frac{G^2}{\mu nK}\min\Bigl\{1,\ \frac{\kappa}{nK}+\frac{\kappa^2}{K^2}\Bigr\}\Bigr),
\]
which coincides with the SGD rate $G^2/(\mu nK)$ unless $K\gtrsim\kappa$. For convex smooth components, \citet{cha2023lower} proved the lower bound $\Omega(\nu^2/(\mu nK))$ for $K\lesssim\kappa$, and \citet{kim2026phase} supplied a matching constant-stepsize upper bound for the last-iterate squared distance, so that \RR{} matches the worst-case rate of SGD below $K\asymp\kappa$ and improves on it above. The small-epoch regime of deterministic \IG, which is slower still on ill-conditioned problems, is analyzed by \citet{kim2025incremental}.

\subsubsection*{Lower bounds}
\begin{table}[t]
\centering\footnotesize
\caption{Lower bounds for shuffling SGD on smooth strongly convex finite sums. All are for constant stepsizes. ``Any $\eta$'' means the bound holds for every constant stepsize; otherwise the stepsize range is given.}\label{tab:sc-lb}
\begin{tabularx}{\textwidth}{@{}P{1.4in}P{1.3in}P{1.95in}Y@{}}
\toprule
Source & Method, output & Lower bound (objective gap) & Hard instance\\
\midrule
\citet{safran2020how} & \RR, last, any $\eta$ & $\Omega\bigl(\frac{1}{(nK)^2}+\frac{1}{nK^3}\bigr)$ & quadratic\\
\citet{safran2020how} & \SO, last, any $\eta$ & $\Omega\bigl(\frac{1}{nK^2}\bigr)$ & quadratic\\
\citet{safran2020how} & \IG, last, any $\eta$ & $\Omega\bigl(\frac{1}{K^2}\bigr)$ & quadratic\\
\citet{rajput2020closing} & \RR, last, constant $\eta$ & $\Omega\bigl(\frac{1}{nK^2}\bigr)$ & smooth, strongly convex, not quadratic\\
\citet{safran2021only}, Thm.~2 & \RR, last, any $\eta$ & $\Omega\bigl(\frac{G^2}{\mu nK}\min\bigl\{1,\frac{\kappa}{nK}+\frac{\kappa^2}{K^2}\bigr\}\bigr)$ & diagonal quadratic, $d=3$\\
\citet{safran2021only}, Thm.~1 & \SO, last, any $\eta$ & $\Omega\bigl(\frac{G^2}{\mu nK}\min\bigl\{1,\frac{\kappa}{K}\bigr\}\bigr)$ & diagonal quadratic, $d=2$\\
\citet{cha2023lower}, Thm.~3.1 & \RR, last, any $\eta$ & $\Omega\bigl(\frac{L\nu^2}{\mu^2nK^2}\bigr)$ if $K\gtrsim\kappa$; $\Omega\bigl(\frac{\nu^2}{\mu nK}\bigr)$ if $K\lesssim\kappa$ & convex components, $d=3$\\
\citet{cha2023lower}, Thm.~3.3 & \RR, any weighted average, $\eta\lesssim\frac{1}{nL}$ & $\Omega\bigl(\frac{L\nu^2}{\mu^2nK^2}\bigr)$ if $K\gtrsim\kappa$ & convex components, $d=2$\\
\citet{cha2023lower}, Thm.~4.1 & any permutations, weighted average, any $\eta$ & $\Omega\bigl(\frac{L\nu^2}{\mu^2n^2K^2}\bigr)$ & convex components, $d=4$\\
\citet{cha2023lower}, Thm.~4.5 & any permutations, weighted average, any $\eta$ & $\Omega\bigl(\frac{L^2\nu^2}{\mu^3n^2K^2}\bigr)$ for $\kappa\ge8n$, large $K$ & nonconvex components, $f$ strongly convex\\
\bottomrule
\end{tabularx}
\end{table}
Table~\ref{tab:sc-lb} supports four conclusions.
\begin{enumerate}[leftmargin=1.6em,itemsep=2pt]
\item \emph{Quadratic versus non-quadratic.} The bound $\Omega(1/(nK^2))$ of \citet{rajput2020closing} shows that without second-order structure the $1/(nK)^2$ rate is unattainable: with a Lipschitz Hessian, $\Omega(1/(nK)^2+1/(nK^3))$ is the correct order and is attained (Theorem~\ref{thm:li-hess}).
\item \emph{Conditioning.} For convex components, $\Omega(L\nu^2/(\mu^2nK^2))$ matches the upper bounds of \citet{liu2024last} and \citet{cha2023lower} up to logarithms, in all of $n$, $K$, $L$, $\mu$. For stepsizes $\eta\lesssim1/(nL)$, no weighted average does better (Thm.~3.3 of \citep{cha2023lower}).
\item \emph{Epochs.} Below $K\asymp\kappa$ no constant stepsize makes \RR{} beat the SGD rate in the worst case.
\item \emph{Permutations.} No permutation-based SGD can beat $1/(n^2K^2)$, and GraB attains this order up to $\kappa$ and a herding constant \citep{lu2022grab,cha2023lower}. \RR{} is therefore suboptimal among permutation schemes by a factor $n$ for large $K$.
\end{enumerate}

\subsection{Polyak--\L{}ojasiewicz objectives}
\label{sec:pl}
Suppose $\frac12\|\nabla f(x)\|^2\ge\mu(f(x)-f_\star)$ and the $f_i$ are $L$-smooth but not necessarily convex.
\begin{theorem}[\citet{ahn2020sgd}, Theorem~1]\label{thm:ahn-pl}
Assume in addition bounded gradients $\|\nabla f_i\|\le G$ on the relevant set. For \RR{} with $\eta=2\log(n^{1/2}K)/(\mu nK)$ and $K\ge10\kappa\log(n^{1/2}K)$, with probability at least $1-\delta$,
\[
\min_{k\le K}f(x_k)-f_\star\le\frac{f(x_0)-f_\star}{nK^2}+\cO\Bigl(\frac{L^2G^2}{\mu^3}\cdot\frac{\log^2(nK)\log(nK/\delta)}{nK^2}\Bigr).
\]
\end{theorem}
\citet{nguyen2021unified} prove $\tO(1/K^2)$ for arbitrary permutations, with a further factor $1/n$ under random reshuffling, under related assumptions, and \citet{yun2022minibatch} extend Theorem~\ref{thm:ahn-pl} to distributed variants (Section~\ref{sec:fed}). Under the Kurdyka--\L{}ojasiewicz inequality with diminishing stepsizes, \citet{li2023kl} prove convergence of the whole sequence with exponent-dependent rates.

\paragraph{Lower bounds.}
Strongly convex functions are PL, so $\Omega(L\nu^2/(\mu^2nK^2))$ applies and the rate is tight in $(n,K)$. The upper bound carries one more factor of $\kappa$. For \emph{arbitrary} permutations on PL objectives with nonconvex components, \citet[Thm.~4.5]{cha2023lower} prove $\Omega(L^2\nu^2/(\mu^3n^2K^2))$, which matches GraB in every parameter: this suggests, but does not prove, that $L^2/\mu^3$ is the right constant for \RR{} when components are nonconvex.

\subsection{Convex smooth objectives}
\label{sec:convex}
Let each $f_i$ be convex and $L_i$-smooth, with a minimizer $x_\star$. SGD attains $\cO(\widehat LD^2/(nK)+\sigma_\star D/\sqrt{nK})$.

\begin{table}[t]
\centering\footnotesize
\caption{Smooth convex \RR. All bounds are on $\E[f(\cdot)-f_\star]$ for constant $\eta$; $\ell$ denotes a logarithmic factor in $nK$.}\label{tab:convex}
\begin{tabularx}{\textwidth}{@{}P{1.45in}P{0.95in}P{2.1in}Y@{}}
\toprule
Source & Stepsize range & Bound & Output\\
\midrule
\citet{mishchenko2020random}, Thm.~3 & $\eta\le\frac{1}{\sqrt2Ln}$ & $\frac{D^2}{2\eta nK}+\frac{\eta^2Ln\sigsq}{4}$ & epoch average\\
\citet{cai2024primal} & $\eta\lesssim\frac{1}{nL}$ & $\cO\bigl(\frac{D^2}{\eta nK}+\eta^2nL\sigsq\bigr)$, with refined smoothness constants & average\\
\citet{liu2024last}, Thm.~4.4 & $\eta\lesssim\frac{1}{nL\sqrt{\ell}}$ & $\tO\bigl(\frac{D^2}{\eta nK}+\eta^2nL\sigsq\bigr)$ & last\\
\citet{cai2025forgetting} & $\eta\lesssim\frac{1}{nL\sqrt{\ell}}$ & $\tO\bigl(\frac{D^2}{\eta nK}+\eta^2nL\sigsq\bigr)$ & last\\
\citet{liu2026dominates}, Thm.~1 & $\eta\le\frac{1}{6\widehat L}$ & $\frac{6D^2}{\eta nK}+51\sigsq\min\{\eta,\eta^2n\overline L\}$ & weighted average\\
\citet{chen2026largesteps}, Thm.~1 & $\eta\le\frac{1}{1024L\ell}$ & $\cO\bigl(\frac{D^2}{\eta nK}+\ell^{3/2}\sigsq\min\{\eta,\eta^2nL\}\bigr)$ & last (any prescribed inner iterate)\\
\citet{liuguohan2026shadow} & nonincreasing $\eta_k$, not $\propto1/n$ & last-iterate bounds via a shadow sequence & last\\
\bottomrule
\end{tabularx}
\end{table}

Until 2026 every analysis required $\eta\lesssim1/(nL)$ (Table~\ref{tab:convex}). Optimizing the bound of \citet{mishchenko2020random} under that restriction gives
\begin{equation}\label{eq:convex-small}
\cO\Bigl(\frac{LD^2}{K}+\frac{L^{1/3}\sigma_\star^{2/3}D^{4/3}}{n^{1/3}K^{2/3}}\Bigr),
\end{equation}
which beats SGD only when $K\gtrsim nL^2D^2/\sigsq$, in particular the first term is $n$ times larger than the corresponding SGD term. The restriction was removed by \citet{liu2026dominates}:
\begin{theorem}[\citet{liu2026dominates}, Theorem~1 and Corollary~1]\label{thm:liu-convex}
Let each $f_i$ be convex and $L_i$-smooth. For any stepsizes $\eta_k\le1/(6\widehat L)$, with $H_K=\sum_{k\le K}\eta_k$ and $\bar x_K=\frac{1}{nH_K}\sum_k\eta_k\sum_{i<n}x_{k,i}$,
\[
\E[f(\bar x_K)-f_\star]\le\frac{6D^2}{nH_K}+51\,\sigsq\min\Bigl\{\frac{\sum_k\eta_k^2}{H_K},\ \frac{n\overline L\sum_k\eta_k^3}{H_K}\Bigr\}.
\]
With the best constant stepsize,
\begin{equation}\label{eq:convex-opt}
\E[f(\bar x_K)-f_\star]\lesssim\frac{\widehat LD^2}{nK}+\min\Bigl\{\frac{\sigma_\star D}{\sqrt{nK}},\ \Bigl(\frac{\overline L\sigsq D^4}{nK^2}\Bigr)^{1/3}\Bigr\}.
\end{equation}
\end{theorem}
The right-hand side of \eqref{eq:convex-opt} is never larger than the SGD rate, for every $K\ge1$, and is strictly smaller once $K\gtrsim n\overline L^2D^2/\sigsq$. \citet{chen2026largesteps} prove the same bound up to logarithmic factors for the last iterate with $\eta\lesssim1/(L\log(nK))$, and \citet{liuguohan2026shadow} give a complementary last-iterate analysis for nonincreasing stepsize sequences. The journal-length version \citep{liu2026rrconvex} adds lower bounds (below) and an extension to quadratic growth, a relaxation of strong convexity.

\paragraph{Lower bounds.}
\citet[Cor.~3.5]{cha2023lower} prove, for \RR{} with any weighted average, constant $\eta\lesssim1/(nL)$ and $K\gtrsim nL^2D^2/\nu^2$, that
\[
\E[f(\hat x)-f_\star]=\Omega\Bigl(\frac{L^{1/3}\nu^{2/3}D^{4/3}}{n^{1/3}K^{2/3}}\Bigr).
\]
This matches the second term of \eqref{eq:convex-small} and the last term of \eqref{eq:convex-opt}, so the rate is tight in the many-epoch regime. The stepsize and epoch restrictions of this bound left the large-step, few-epoch regime open; \citet{liu2026rrconvex} reports algorithm-dependent lower bounds for \RR{} and for SGD that, with Theorem~\ref{thm:liu-convex}, give nearly sharp worst-case characterizations of both. For arbitrary permutations the upper bound is $\tO(L^{1/3}\sigma_\star^{2/3}D^{4/3}/K^{2/3})$ \citep{mishchenko2020random,liu2024last}, a factor $n^{1/3}$ worse.

\subsection{Convex nonsmooth objectives}
\label{sec:nonsmooth}
Let each $f_i$ be convex and $G$-Lipschitz. The classical incremental subgradient bound is $\cO(GD/\sqrt K)$ for the best or averaged iterate \citep{nedic2001incremental}, which is the rate of full subgradient descent with $K$ steps and shows no benefit from the $n$ updates per epoch.
\begin{itemize}[leftmargin=1.5em,itemsep=2pt]
\item \citet{liu2024last} prove $\cO(GD/\sqrt K)$ for the \emph{last iterate} under any permutation, and $\tO(G^2/(\mu K))$ when a $\mu$-strongly convex regularizer is present.
\item For the average of all iterates, \citet{koren2022benign} prove the rate $\cO(GD\,n^{-1/4}K^{-1/2})$ for \RR{} and the rate $\cO(GD\,n^{-1/4}K^{-1/4})$ for \SO.
\item \citet{liu2025nonsmooth} improve the last-iterate rates of \RR{} and \SO{} beyond those of proximal (sub)gradient descent, and obtain the first nearly optimal rate for the suffix average under \RR, matching the lower bound below up to logarithms.
\end{itemize}
\paragraph{Lower bound.}
\citet[Thm.~5]{koren2022benign} show that for \RR{} and \SO, any suffix average, and stepsize $\eta\le1/\sqrt{2nK}$, the empirical optimization error is
$\Omega\bigl(\min\{1,\ \eta\sqrt{n/J}+1/(\eta nK)+\eta\}\bigr)$ (in normalized units, with $J$ the number of averaged epochs), which after tuning gives $\Omega(n^{-1/4}K^{-3/4})$. With $K=1$ this is the $\Omega(n^{-1/4})$ bound for one-pass without-replacement SGD. Since $n^{-1/4}K^{-3/4}\ge(nK)^{-1/2}$ exactly when $K\le n$, without smoothness reshuffling cannot beat the with-replacement rate $GD/\sqrt{nK}$ in the worst case unless $K\gtrsim n$.

\subsection{Nonconvex smooth objectives}
\label{sec:nonconvex}
Let $f$ be bounded below by $f_{\inf}$ and the $f_i$ be $L$-smooth.
\begin{theorem}[\citet{mishchenko2020random}, Theorem~4]\label{thm:mish-nc}
Assume $\frac1n\sum_i\|\nabla f_i(x)-\nabla f(x)\|^2\le2A(f(x)-f_{\inf})+B^2$ for all $x$. If $\eta\le\min\{(2Ln)^{-1},(AL^2n^2K)^{-1/3}\}$, then \RR{} satisfies
\[
\min_{0\le k<K}\E\|\nabla f(x_k)\|^2\le\frac{12\Delta}{\eta nK}+2\eta^2L^2nB^2 .
\]
\end{theorem}
For $A=0$, optimizing $\eta$ gives $\cO\bigl(L\Delta/K+(LB\Delta)^{2/3}/(n^{1/3}K^{2/3})\bigr)$, that is, $nK=\cO(nL\Delta/\eps^2+\sqrt n\,LB\Delta/\eps^3)$ gradient evaluations for $\E\|\nabla f\|^2\le\eps^2$, against $\cO(L\Delta/\eps^2+LB^2\Delta/\eps^4)$ for SGD. \citet{nguyen2021unified} obtain the same order for \RR{} and $\cO(K^{-2/3})$ for arbitrary permutations. Refinements address other aspects:
\begin{itemize}[leftmargin=1.5em,itemsep=2pt]
\item \emph{High probability.} \citet{yu2023highprob} obtain the same complexity with high probability, without modifying the algorithm, and a last-iterate guarantee for a computable stopping rule.
\item \emph{Sequence convergence.} Under the KL inequality the iterates converge to a single stationary point \citep{li2023kl}.
\item \emph{Generalized smoothness.} \citet{he2025beyond} replace global Lipschitz smoothness by weaker conditions and recover rates for nonconvex, convex and strongly convex problems, for \RR{} and arbitrary shuffling.
\item \emph{Momentum.} \citet{tran2021momentum} analyze a shuffling momentum method with the same order of complexity.
\end{itemize}
\paragraph{Lower bounds.}
No lower bound specific to \RR{} is known for smooth nonconvex finite sums. The general finite-sum lower bound $\Omega(\sqrt n\,L\Delta/\eps^2)$ for incremental first-order methods \citep{fang2018spider} is attained by variance-reduced methods and does not separate \RR{} from SGD. Whether $n^{-1/3}K^{-2/3}$ is the exact rate of plain \RR{} is open.

\subsection{Beyond plain reshuffling: variance reduction and permutation design}
\label{sec:beyond}
\paragraph{Variance reduction.}
Control variates remove the $\sigsq$ term and give linear convergence under strong convexity. \citet{malinovsky2023variance} analyze RR-SVRG and SO-SVRG: the number of epochs is $\cO(\kappa^{3/2}\log(1/\eps))$ in general, $\cO(\kappa\log(1/\eps))$ when $n\gtrsim\kappa$, and $\cO(\kappa\sqrt{\kappa/n}\log(1/\eps))$ when each $f_i$ is strongly convex and $n$ is large; for convex problems they obtain $\cO(L/\eps)$. \citet{beznosikov2021sarah} give a shuffled SARAH variant that needs no full-gradient computations. These epoch counts remain above the $\cO((n+\sqrt{n\kappa})\log(1/\eps))$ gradient complexity of accelerated with-replacement variance reduction, and no lower bound specific to shuffled variance reduction is known.

\paragraph{Better permutations.}
The lower bound $\Omega(L\nu^2/(\mu^2n^2K^2))$ for arbitrary permutations \citep{cha2023lower} is a factor $n$ below the \RR{} rate. Flip-flop improves \RR{} on quadratics \citep{rajput2022permutation}, while GraB attains $\tO(H^2L^2\nu^2/(\mu^3n^2K^2))$ with a herding constant $H$ \citep{lu2022grab,cha2023lower}, which is optimal in $(n,K)$ and, for nonconvex components, in $\kappa$.

\newpage\section{Proximal and composite problems}
\label{sec:prox}
Consider
\begin{equation}\label{eq:composite}
\min_{x\in\R^d}P(x):=f(x)+\psi(x),\qquad f=\frac1n\sum_{i=1}^nf_i,
\end{equation}
with $\psi$ proper, closed and (unless stated) convex; constraints are the case $\psi=I_X$. Write $x^\dagger$ for a minimizer of $P$. The standard method, ProxRR \citep{mishchenko2022prox}, applies the proximal map \emph{once per epoch}:
\begin{equation}\label{eq:proxrr}
x_{k,i+1}=x_{k,i}-\eta\nabla f_{\pi_k(i+1)}(x_{k,i})\ \ (i=0,\dots,n-1),\qquad x_{k+1}=\prox_{n\eta\psi}(x_{k,n}).
\end{equation}
Two quantities replace $\sigsq$. At a composite solution $\nabla f(x^\dagger)\ne0$ in general, and we set
\[
\beta_\star:=\|\nabla f(x^\dagger)\|,\qquad
\sigma_\star^2:=\frac1n\sum_{i=1}^n\|\nabla f_i(x^\dagger)-\nabla f(x^\dagger)\|^2 .
\]
The first measures the \emph{splitting error} of taking $n$ gradient steps before one prox; it is present even when all components are identical. Every bound below contains the combination $\sigma_\star^2+n\beta_\star^2$ or an equivalent.

\begin{table}[h]
\centering\footnotesize
\caption{Composite problems \eqref{eq:composite} with one prox per epoch. Rates after tuning a constant stepsize; exponential terms omitted. $d^2=\E\|x_K-x^\dagger\|^2$, $P=\E[P(x_K)-P_\star]$.}\label{tab:prox}
\begin{tabularx}{\textwidth}{@{}P{1.45in}P{1.55in}P{2.15in}Y@{}}
\toprule
Source & Class & Rate & Output, metric\\
\midrule
\citet{mishchenko2022prox} & $f_i$ $\mu$-strongly convex, smooth & $\tO\bigl(\frac{L}{\mu^3}\bigl[\frac{\sigma_\star^2}{nK^2}+\frac{\beta_\star^2}{K^2}\bigr]\bigr)$ & last, $d^2$\\
\citet{mishchenko2022prox} & $f_i$ convex, smooth; $\psi$ $\mu$-strongly convex & $\tO\bigl(\frac{L}{\mu^3}\bigl[\frac{\sigma_\star^2}{nK^2}+\frac{\beta_\star^2}{K^2}\bigr]\bigr)$ & last, $d^2$\\
\citet{liu2024last}, Thm.~4.6 & $f_i$ convex, smooth; $f$ $\mu$-strongly convex & $\tO\bigl(\frac{L}{\mu^2}\bigl[\frac{\sigma_\star^2}{nK^2}+\frac{\beta_\star^2}{K^2}\bigr]\bigr)$ & last, $P$\\
\citet{li2026prefix}, Cor.~6.5 & $f_i$ smooth, nonconvex; $f$ strongly convex, $\nu$-H\"older Hessian, $\nu\ge\frac12$ & $\tO\bigl(\frac{\beta_\star^2}{K^2}+\frac{1}{(nK)^2}+\frac{1}{nK^3}\bigr)$ [$K\gtrsim\kappa^2$] & last, $d^2$\\
\citet{liu2024last}, Thm.~4.4 & $f_i$ convex, smooth & $\tO\bigl(\frac{L^{1/3}(\sigma_\star^2+n\beta_\star^2)^{1/3}D^{4/3}}{n^{1/3}K^{2/3}}\bigr)$ & last, $P$\\
\citet{liu2024last}, Thm.~4.7, 4.10 & $f_i$ convex, $G$-Lipschitz & $\cO\bigl(\frac{GD}{\sqrt K}\bigr)$; $\tO\bigl(\frac{G^2}{\mu K}\bigr)$ if $\psi$ is $\mu$-strongly convex & last, $P$\\
\citet{liu2025nonsmooth} & $f_i$ convex, $G$-Lipschitz & faster than proximal GD for \RR/\SO; nearly optimal suffix average & last / suffix\\
\citet{qiu2025normal} & $f_i$ smooth, nonconvex; nonsmooth $\psi$ & $\cO\bigl(n^{-1/3}K^{-2/3}\bigr)$; linear under PL and interpolation & normal-map stationarity\\
\midrule
\citet{li2026prefix}, Thm.~6.8 & \LB: identical components, $L=\mu$ & $\Omega\bigl(\frac{\beta_\star^2}{\mu^2K^2}\bigr)$, any constant $\eta\le\frac{1}{2\mu}$ & last, $d^2$\\
\citet{li2026prefix}, Cor.~6.9 & \LB: Lipschitz Hessian & $\Omega\bigl(\frac{\beta_\star^2}{K^2}+\frac{1}{(nK)^2}+\frac{1}{nK^3}\bigr)$ & last, $d^2$\\
\bottomrule
\end{tabularx}
\end{table}

\subsection{Strongly convex composite problems}
\begin{theorem}[\citet{mishchenko2022prox}]\label{thm:proxrr}
Let each $f_i$ be convex and $L$-smooth and $\psi$ proper, closed, convex. Define the shuffling radius
\[
\sigma_{\mathrm{rad}}^2(\eta)=\max_{1\le j<n}\frac{1}{\eta^2}\,\E_\pi D_{f_{\pi(j+1)}}\bigl(x^\dagger_j,x^\dagger\bigr),\qquad
x^\dagger_j=x^\dagger-\eta\sum_{r\le j}\nabla f_{\pi(r)}(x^\dagger),
\]
with $D_h$ the Bregman divergence of $h$. Then $\sigma_{\mathrm{rad}}^2\le\frac{Ln}{2}\bigl(n\beta_\star^2+\frac12\sigma_\star^2\bigr)$, and ProxRR with $\eta\le1/L$ satisfies:
\begin{enumerate}[label=\textup{(\alph*)},leftmargin=2em,itemsep=2pt]
\item if every $f_i$ is $\mu$-strongly convex:
$\ \E\|x_K-x^\dagger\|^2\le(1-\eta\mu)^{nK}D^2+\dfrac{2\eta^2\sigma_{\mathrm{rad}}^2}{\mu}$;
\item if $\psi$ is $\mu$-strongly convex:
$\ \E\|x_K-x^\dagger\|^2\le(1+2\eta\mu n)^{-K}D^2+\dfrac{\eta^2\sigma_{\mathrm{rad}}^2}{\mu}$.
\end{enumerate}
\end{theorem}
With $\eta\asymp\log(nK)/(\mu nK)$ the residual is $\tO\bigl(\frac{L}{\mu^3}[\sigma_\star^2/(nK^2)+\beta_\star^2/K^2]\bigr)$. When $\psi=0$ the bound reduces to Theorem~\ref{thm:mish-sc}(a). The same paper treats decreasing stepsizes and importance resampling; it contains no nonconvex result and no lower bound.

\citet{liu2024last} prove the last-iterate \emph{objective} bound $\tO\bigl(L(\sigma_\star^2+n\beta_\star^2)/(\mu^2nK^2)\bigr)$ with only $f$ strongly convex, a factor $\kappa$ better than what Theorem~\ref{thm:proxrr} gives for the objective. \citet{li2026prefix} sharpens the noise term under second-order regularity:
\begin{theorem}[\citet{li2026prefix}, Theorem~6.4 and Corollary~6.5]\label{thm:li-prox}
Let each $f_i$ be $L$-smooth, $f$ be $\mu$-strongly convex with $\nu$-H\"older Hessian (constant $\rho_\nu$), and $\psi$ be proper, closed, convex. For ProxRR with $n\eta\le\mu/(64L^2)$ and all $K\ge1$,
\[
\E\|x_K-x^\dagger\|^2\le e^{-\mu\eta nK/2}D_c^2+\frac{18L^2}{\mu^2}(n\eta)^2\beta_\star^2+\frac{64L^2G_c^2}{\mu^2}\eta^2+\frac{6L^2G_c^2}{\mu}n^2\eta^3+C_\nu\,n^{1+\nu}\eta^{2+2\nu},
\]
where $D_c,G_c$ are the analogues of $D_0,G_0$ in \eqref{eq:li-smooth} at $x^\dagger$ and $C_\nu$ depends on $\rho_\nu,G_c,\mu,\nu$. With $\eta=4\log(nK)/(\mu nK)$, $K\ge256\kappa^2\log(nK)$ and $\nu\ge1/2$,
\[
\E\|x_K-x^\dagger\|^2=\tO\Bigl(\frac{\beta_\star^2}{K^2}+\frac{1}{(nK)^2}+\frac{1}{nK^3}\Bigr).
\]
\end{theorem}

\paragraph{Lower bounds.}
The $\beta_\star^2/K^2$ term cannot be removed. \citet[Thm.~6.8]{li2026prefix} constructs a two-dimensional instance with identical components, $L=\mu$ and $\beta_\star=\lambda$, on which ProxRR with any constant stepsize $0<\mu\eta\le1/2$ satisfies $\|x_K-x^\dagger\|^2\ge c\,\lambda^2/(\mu^2K^2)$ deterministically. Combined with the quadratic instance of \citet{safran2020how}, this gives $\Omega(\beta_\star^2/K^2+(nK)^{-2}+(nK^3)^{-1})$ \citep[Cor.~6.9]{li2026prefix}, matching Theorem~\ref{thm:li-prox} up to logarithms. Consequences:
\begin{itemize}[leftmargin=1.5em,itemsep=2pt]
\item ProxRR is tight in $(n,K,\beta_\star)$ for strongly convex composite problems.
\item Because the splitting term has no factor $1/n$, ProxRR improves on proximal SGD (rate $\sigma_\star^2/(nK)$ up to conditioning) only when, roughly, $K\gtrsim n\beta_\star^2/\sigma_\star^2$. It always saves a factor $n$ in proximal evaluations.
\item The lower bound is for one prox per epoch with a constant stepsize. Whether a different placement of the prox, or a correction step, avoids the splitting term at the same prox cost is open.
\end{itemize}

\subsection{Convex composite problems}
For convex smooth components, \citet[Thm.~4.4]{liu2024last} prove
\[
\E[P(x_K)-P_\star]=\tO\Bigl(\frac{L^{1/3}(\sigma_\star^2+n\beta_\star^2)^{1/3}D^{4/3}}{n^{1/3}K^{2/3}}\Bigr)
\]
for the last iterate of \RR{} and \SO; for arbitrary permutations the factor $n^{-1/3}$ is lost. The analysis requires $\eta\lesssim1/(nL)$. The large-stepsize results of Section~\ref{sec:convex} \citep{liu2026dominates,chen2026largesteps} are stated for unconstrained problems without a regularizer, so the composite analogue of \eqref{eq:convex-opt} is open. The only lower bound is the $\psi=0$ bound of \citet{cha2023lower}; a lower bound exhibiting the $\beta_\star$ dependence in the convex case is not known.

For Lipschitz (nonsmooth) components the results of Section~\ref{sec:nonsmooth} hold in the composite setting \citep{liu2024last,liu2025nonsmooth}, and the lower bound of \citet{koren2022benign} applies.

\subsection{Nonconvex composite problems}
With nonconvex components the proximal-gradient mapping is hard to control along a shuffled trajectory. \citet{qiu2025normal} replace it with the normal map and propose norm-PRR. They prove a complexity of $\cO(n^{-1/3}K^{-2/3})$ for a normal-map stationarity measure, improving the previously known bounds for this class by a factor $n^{-1/3}$ and matching the smooth rate of Theorem~\ref{thm:mish-nc}; linear convergence under a global PL condition with interpolation; and convergence of the whole sequence, with last-iterate rates, under a local KL inequality. No lower bound is known for this class.

\newpage
\section{Federated and distributed optimization}
\label{sec:fed}
There are $M$ clients; client $m$ holds $N$ components $f^m_1,\dots,f^m_N$ and
\[
f(x)=\frac1M\sum_{m=1}^Mf^m(x),\qquad f^m(x)=\frac1N\sum_{i=1}^Nf^m_i(x).
\]
Each client reshuffles its own data. An epoch is one pass of every client over its local data; clients synchronize every $B$ local steps. Two protocols are distinguished \citep{yun2022minibatch}: in \emph{minibatch \RR} the server averages the $M$ gradients at a common iterate at each step (with batches of size $B$), and in \emph{local \RR} each client takes $B$ local steps between averagings. FedRR \citep{mishchenko2022prox} is local \RR{} with $B=N$. Heterogeneity is measured within clients by $\nu$ ($\|\nabla f^m_i-\nabla f^m\|\le\nu$) and across clients by $\tau$ ($\|\nabla f^m-\nabla f\|\le\tau$).

\begin{table}[h]
\centering\footnotesize
\caption{Federated and distributed reshuffling. Upper and lower bounds on the objective gap after $K$ epochs unless noted; exponential terms omitted.}\label{tab:fed}
\begin{tabularx}{\textwidth}{@{}P{1.35in}P{1.2in}P{2.5in}Y@{}}
\toprule
Source & Method, class & Bound & Type\\
\midrule
\citet{yun2022minibatch}, Thm.~1 & minibatch \RR, PL & $\tO\bigl(\frac{L^2}{\mu^3}\frac{\nu^2}{MNK^2}\bigr)$ [$K\gtrsim\kappa$] & \UB\\
\citet{yun2022minibatch}, Thm.~3 & minibatch \RR, strongly convex & $\Omega\bigl(\frac{\nu^2}{\mu MNK^2}\bigr)$ if $K\gtrsim\kappa$; $\Omega\bigl(\frac{\nu^2}{\mu MNK}\bigr)$ if $K\lesssim\kappa$ & \LB\\
\citet{yun2022minibatch}, Thm.~2 & local \RR, PL & $\tO\bigl(\frac{L^2}{\mu^3}\bigl[\frac{\nu^2}{MNK^2}+\frac{\nu^2B}{N^2K^2}+\frac{\tau^2B^2}{N^2K^2}\bigr]\bigr)$ [$K\gtrsim\rho\kappa$] & \UB\\
\citet{yun2022minibatch}, Thm.~4 & local \RR, homogeneous & $\Omega\bigl(\frac{\nu^2}{\mu MNK^2}+\frac{\nu^2B}{\mu N^2K^2}\bigr)$ if $K\gtrsim\max\{\kappa,\frac{MB}{N}\}$; else $\Omega\bigl(\frac{\nu^2}{\mu MNK}\bigr)$ & \LB\\
\citet{yun2022minibatch}, Prop.~5 & local \RR, heterogeneous & $\Omega\bigl(\frac{\tau^2B^2}{\mu N^2K^2}\bigr)$ & \LB\\
\citet{yun2022minibatch}, Thm.~6 & minibatch \RR{} + synchronized shuffling & $\tO\bigl(\frac{L^2}{\mu^3}\bigl[\frac{\nu^2}{M^2NK^2}+\frac{\lambda^2}{MK^2}\bigr]\bigr)$ & \UB\\
\citet{mishchenko2022prox} & FedRR, strongly convex regularizer, heterogeneous & Theorem~\ref{thm:fedrr}(a), $\|\cdot\|^2$ & \UB\\
\citet{mishchenko2022prox} & FedRR, strongly convex $f^m_i$, homogeneous & Theorem~\ref{thm:fedrr}(b), $\|\cdot\|^2$ & \UB\\
\citet{malinovsky2022server} & Nastya: partial participation, local \RR, server stepsize & rates for strongly convex, convex, nonconvex & \UB\\
\citet{sadiev2024compress} & Q-\RR, DIANA-\RR, Q-/DIANA-Nastya: compression & strongly convex rates; compression variance removed by DIANA-type shifts & \UB\\
\citet{huang2023drr} & D-\RR{} over a network & $\cO(1/K^2)$ strongly convex; $\cO(1/K^{2/3})$ nonconvex & \UB\\
\bottomrule
\end{tabularx}
\end{table}

\subsection{Tight bounds for local and minibatch reshuffling}
\citet{yun2022minibatch} give the only matching pairs of bounds in this setting.
\begin{theorem}[\citet{yun2022minibatch}, Theorems~1 and 2]\label{thm:yun}
Let $f$ be $\mu$-PL with $L$-smooth components, intra-client deviation $\nu$ and inter-client deviation $\tau$. With probability at least $1-\delta$:
\begin{enumerate}[label=\textup{(\alph*)},leftmargin=2em,itemsep=2pt]
\item minibatch \RR{} with $\eta=B\log(MNK^2)/(\mu NK)$ and $K\ge6\kappa\log(MNK^2)$ satisfies
\[
f(x_K)-f_\star\le\frac{f(x_0)-f_\star}{MNK^2}+\tO\Bigl(\frac{L^2}{\mu^3}\cdot\frac{\nu^2}{MNK^2}\Bigr);
\]
\item local \RR{} with $\eta=\log(MNK^2)/(\mu NK)$ and $K\ge7\rho\kappa\log(MNK^2)$ satisfies
\[
f(x_K)-f_\star\le\frac{f(x_0)-f_\star}{MNK^2}+\tO\Bigl(\frac{L^2}{\mu^3}\Bigl[\frac{\nu^2}{MNK^2}+\frac{\nu^2B}{N^2K^2}+\frac{\tau^2B^2}{N^2K^2}\Bigr]\Bigr),
\]
where $\rho\ge1$ is a heterogeneity parameter of the function class that affects only the threshold.
\end{enumerate}
\end{theorem}
\paragraph{Lower bounds.}
For constant stepsizes and strongly convex instances, the same paper proves (Table~\ref{tab:fed}) lower bounds that match Theorem~\ref{thm:yun} term by term, up to a factor $\kappa^2$: $\Omega(\nu^2/(\mu MNK^2))$ for minibatch \RR, and $\Omega\bigl(\frac{1}{\mu}[\nu^2/(MNK^2)+\nu^2B/(N^2K^2)+\tau^2B^2/(N^2K^2)]\bigr)$ for local \RR{} (Theorem~4 and Proposition~5 combined). Three conclusions follow.
\begin{itemize}[leftmargin=1.5em,itemsep=2pt]
\item Both protocols gain a factor $K$ over their with-replacement counterparts, but only for $K\gtrsim\kappa$: for $K\lesssim\kappa$ the lower bound $\Omega(\nu^2/(\mu MNK))$ is the minibatch SGD rate.
\item Local \RR{} is never better than minibatch \RR{} in the worst case: its bound contains the minibatch term plus two non-negative terms, and the lower bounds show these are necessary. The local-update terms $\nu^2B/(N^2K^2)$ and $\tau^2B^2/(N^2K^2)$ are the same as for local SGD; reshuffling improves only the first term.
\item The lower bounds can be bypassed by changing the protocol. With \emph{synchronized shuffling} (clients use coordinated permutations) and near-homogeneous data, the rate improves to $\tO(\nu^2/(M^2NK^2))$ plus a term in the inter-client deviation $\lambda$ (Theorems~6 and 7 of \citep{yun2022minibatch}).
\end{itemize}

\subsection{FedRR}
FedRR is ProxRR applied to a lifted consensus reformulation; each round is one local epoch followed by averaging and, if present, a proximal step for a global regularizer $R$.
\begin{theorem}[\citet{mishchenko2022prox}]\label{thm:fedrr}
Let each $f^m_i$ be convex and $L$-smooth, let $F_m=\sum_{i\le N}f^m_i$ denote the local sum, and let $\eta\le1/L$.
\begin{enumerate}[label=\textup{(\alph*)},leftmargin=2em,itemsep=2pt]
\item (Heterogeneous data.) If $R$ is $\mu$-strongly convex, then
\[
\E\|x_K-x_\star\|^2\le(1+2\eta\mu N)^{-K}D^2+\frac{\eta^2L}{M\mu}\sum_{m=1}^M\Bigl(\|\nabla F_m(x_\star)\|^2+\frac{N}{4}\sigma_{m,\star}^2\Bigr),
\]
where $\sigma_{m,\star}^2$ is the variance of the component gradients of client $m$ at $x_\star$.
\item (Homogeneous data.) If $R\equiv0$, $\nabla F_m(x_\star)=0$ for all $m$ and each $f^m_i$ is $\mu$-strongly convex, then
\[
\E\|x_K-x_\star\|^2\le(1-\eta\mu)^{NK}D^2+\frac{\eta^2LN\sigsq}{\mu}.
\]
\end{enumerate}
\end{theorem}
In (a), with $\eta\asymp\log(K)/(\mu NK)$ the residual is $\tO\bigl(\frac{L}{\mu^3K^2}\cdot\frac1M\sum_m[\|\nabla f^m(x_\star)\|^2+\sigma_{m,\star}^2/(4N)]\bigr)$: the client-drift term $\|\nabla f^m(x_\star)\|^2/K^2$ plays the role of the splitting term $\beta_\star^2/K^2$ of Section~\ref{sec:prox} and has no $1/N$ factor, consistent with the $\tau^2B^2/(N^2K^2)$ term of Theorem~\ref{thm:yun}(b) at $B=N$. In (b) there is no $1/M$ gain in the noise term. The paper gives no lower bound; for $R\equiv0$ the lower bounds of \citet{yun2022minibatch} at $B=N$ apply.

\subsection{Further mechanisms}
The following results address aspects that the tight theory above does not cover. None comes with a lower bound.
\begin{itemize}[leftmargin=1.5em,itemsep=2pt]
\item \emph{Server stepsizes and partial participation.} Nastya \citep{malinovsky2022server} samples a cohort of clients without replacement, runs one local shuffled pass with a small client stepsize, and takes a server step of size up to $\cO(1/L)$; rates are given for strongly convex, convex and nonconvex objectives.
\item \emph{Unbalanced data.} FedShuffle \citep{horvath2023fedshuffle} corrects the objective inconsistency that arises when clients with different $N_m$ run full local epochs \citep{wang2020fednova}, and combines local reshuffling with client sampling and momentum-based variance reduction.
\item \emph{Compression.} \citet{sadiev2024compress} show that compressing gradients directly in \RR{} (Q-\RR) gives no advantage over compressed SGD, because the compression variance dominates; compressing gradient \emph{differences} with learned shifts (DIANA-\RR) restores the reshuffling rate, and the same holds with local steps (Q-Nastya, DIANA-Nastya). See also \citet{malinovsky2022fedcompress}.
\item \emph{Client-level reshuffling.} When the \emph{clients} are visited in a cyclic or reshuffled order, the analysis has the same structure with clients in place of components \citep{cho2023cyclic}.
\item \emph{Decentralized networks.} D-\RR{} \citep{huang2023drr} combines reshuffling with gossip averaging and attains $\cO(1/K^2)$ for strongly convex and $\cO(1/K^{2/3})$ for nonconvex objectives, matching centralized \RR{} in $K$.
\end{itemize}

\newpage
\section{Min--max optimization}
\label{sec:minmax}
Consider $\min_x\max_y\mathcal L(x,y)$ with $\mathcal L=\frac1n\sum_i\mathcal L_i$, and write $z=(x,y)$,
\[
F_i(z)=\begin{pmatrix}\nabla_x\mathcal L_i(x,y)\\-\nabla_y\mathcal L_i(x,y)\end{pmatrix},\qquad F=\frac1n\sum_{i=1}^nF_i,\qquad \sigsq=\frac1n\sum_{i=1}^n\|F_i(z_\star)\|^2 .
\]
Gradient descent--ascent with reshuffling (GDA-\RR) is \eqref{eq:rr} with $\nabla f_i$ replaced by $F_i$. This section covers gradient-type methods classified by the geometry of $\mathcal L$; extragradient methods and general operators are in Section~\ref{sec:vi}. With-replacement SGDA attains $\Theta(1/(nK))$ in the strongly convex--strongly concave case.

\begin{table}[h]
\centering\footnotesize
\caption{Min--max problems. $\Phi(x)=\max_y\mathcal L(x,y)$; $V$ denotes the potential function of the cited source. Exponential terms are shown where the threshold is unusual.}\label{tab:minmax}
\begin{tabularx}{\textwidth}{@{}P{1.3in}P{1.35in}P{2.55in}Y@{}}
\toprule
Source & Method, class & Bound & Type\\
\midrule
\citet{das2022sampling}, Thm.~1 & GDA-\RR/\SO, PPM-\RR/\SO; SC--SC & $\tO\bigl(e^{-K/(5\kappa^2)}+\frac{\kappa^2\sigsq}{\mu^2nK^2}\bigr)$, $\|\cdot\|^2$ & \UB\\
\citet{das2022sampling}, Thm.~2 & GDA, PPM with adversarial order (incl.\ \IG); SC--SC & $\tO\bigl(e^{-K/(5\kappa^2)}+\frac{\kappa^2\sigsq}{\mu^2K^2}\bigr)$, $\|\cdot\|^2$ & \UB\\
\citet{das2022sampling} & GDA-\RR/\SO; SC--SC & $\Omega\bigl(\frac{1}{nK^2}\bigr)$; adversarial order $\Omega\bigl(\frac{1}{K^2}\bigr)$ & \LB\\
\citet{chae2024segffa}, Thm.~5.6 & GDA-\RR, SEG-\RR; SC--SC, Lipschitz Hessians & $\Omega\bigl(\frac{L\sigma^2}{\mu^3nK^3}\bigr)$ if $K>\kappa$; $\Omega\bigl(\frac{\sigma^2}{L\mu nK}\bigr)$ if $K\le\kappa$ & \LB\\
\citet{chae2024segffa}, Thm.~5.5 & SEG-FFA; SC--SC, Lipschitz Hessians & $\tO\bigl(\frac{1}{nK^4}\bigr)$, $\|\cdot\|^2$ & \UB\\
\citet{das2022sampling}, Thm.~3 & AGDA-\RR; two-sided PL, bounded variance & $\tO\bigl(e^{-K/(365\kappa^3)}+\frac{\kappa^8\sigma^2}{\mu_1nK^2}\bigr)$, potential $V$ & \UB\\
\citet{cho2023sgda}, Thm.~2 & sim-/alt-SGDA-\RR; primal PL and dual PL & $\tO\bigl(e^{-K/(12\kappa_1r)}+\frac{\kappa_1^2r^3B}{\mu_1nK^2}\bigr)$, potential $V$, $r\gtrsim\kappa_2^2$ & \UB\\
\citet{cho2023sgda}, Thm.~1 & sim-/alt-SGDA-\RR; nonconvex--PL & $\cO\bigl(\frac{rLV_0}{K}+r\bigl(\frac{L^2BV_0^2}{nK^2}\bigr)^{1/3}\bigr)$, $\frac1K\sum_k\E\|\nabla\Phi(x_k)\|^2$ & \UB\\
\citet{trandinh2024minimax} & shuffling methods; nonconvex--linear, nonconvex--strongly concave & best known oracle complexity among shuffling methods for these classes & \UB\\
\bottomrule
\end{tabularx}
\end{table}

\subsection{Strongly convex--strongly concave problems}
\begin{theorem}[\citet{das2022sampling}, Theorem~1]\label{thm:das}
Let $F$ be $\mu$-strongly monotone and each $F_i$ be $L$-Lipschitz (the $F_i$ need not be monotone), $\kappa=L/\mu$. GDA-\RR, GDA-\SO{} and the reshuffled proximal-point method with stepsize $\eta=\min\{\mu/(5nL^2),\,2\log(\|F(z_0)\|n^{1/2}K/\mu)/(\mu nK)\}$ satisfy, for every $K\ge1$,
\[
\E\|z_K-z_\star\|^2\le2e^{-K/(5\kappa^2)}\|z_0-z_\star\|^2+\frac{\bigl(2\mu^2+8\kappa^2\sigsq\bigr)\log^3\!\bigl(\|F(z_0)\|n^{1/2}K/\mu\bigr)}{\mu^2nK^2}.
\]
\end{theorem}
The polynomial term dominates for $K\ge10\kappa^2\log(n^{1/2}K)$. For an adversarially chosen order (which includes \IG) the same holds with $nK^2$ replaced by $K^2$. The threshold $\kappa^2$, rather than $\kappa$ as in minimization, comes from the stepsize restriction $\eta\lesssim\mu/(nL^2)$ of gradient-type methods on monotone operators.

\paragraph{Lower bounds.}
Minimization is a special case, so the bounds of Table~\ref{tab:sc-lb} apply to GDA-\RR: $\Omega(1/(nK^2))$ for \RR{} and \SO{} and $\Omega(1/K^2)$ for \IG{} \citep{das2022sampling,rajput2020closing,safran2020how}. Theorem~\ref{thm:das} is therefore tight in $(n,K)$. The dependence on $\kappa$ is not settled: the upper bound has $\kappa^2\sigsq/\mu^2=L^2\sigsq/\mu^4$ and threshold $\kappa^2$, while the transferred lower bound has $L\nu^2/\mu^2$ and threshold $\kappa$.

When the components have Lipschitz Hessians the $\Omega(1/(nK^2))$ instance is excluded. For that class, \citet[Thm.~5.6]{chae2024segffa} prove that GDA-\RR{} and SEG-\RR{} with any constant stepsizes satisfy
\[
\E\|z_K-z_\star\|^2=\begin{cases}\Omega\bigl(\sigma^2/(L\mu nK)\bigr),&K\le\kappa,\\[2pt]\Omega\bigl(L\sigma^2/(\mu^3nK^3)\bigr),&K>\kappa.\end{cases}
\]
In the same class, their method SEG-FFA (extragradient with flip-flop shuffling and an anchoring step) attains $\tO(1/(nK^4))$, so that for large $K$ it is provably faster than GDA-\RR{} and SEG-\RR. No lower bound for SEG-FFA is known.

\subsection{Problems with Polyak--\L{}ojasiewicz structure}
\paragraph{Two-sided PL.}
If $\mathcal L(\cdot,y)$ is $\mu_1$-PL and $-\mathcal L(x,\cdot)$ is $\mu_2$-PL, alternating GDA with reshuffling and stepsize ratio of order $\kappa^2$ satisfies \citep[Thm.~3]{das2022sampling}
\[
\E V(z_K)\le e^{-K/(365\kappa^3)}V(z_0)+\frac{(\mu_1+c\,\kappa^8\sigma^2)\log^2\!\bigl(V(z_0)n^{1/2}K\bigr)}{\mu_1nK^2},
\]
under a uniform bound $\sigma^2$ on the component variance, with $\kappa=\max\{L/\mu_1,L/\mu_2\}$; the same rate holds for the squared distance to the set of saddle points. The lower bound $\Omega(1/(nK^2))$ transfers from minimization, so the rate is tight in $(n,K)$ after the threshold $K\gtrsim\kappa^3$.

\paragraph{Nonconvex--PL and primal-PL--PL.}
\citet{cho2023sgda} analyze simultaneous and alternating SGDA-\RR{} when only $-\mathcal L(x,\cdot)$ is $\mu_2$-PL, with stepsize ratio $r\ge14\kappa_2^2$, $\kappa_2=L/\mu_2$, and the variance condition of Theorem~\ref{thm:mish-nc} with constants $(A,B)$:
\[
\frac1K\sum_{k=1}^K\E\|\nabla\Phi(x_k)\|^2=\cO\Bigl(\frac{rLV_0}{K}\sqrt{1+A/n}+r\Bigl(\frac{L^2BV_0^2}{nK^2}\Bigr)^{1/3}\Bigr).
\]
For $A=0$ and $r\asymp\kappa_2^2$ this is $\cO(\kappa_2^3\sqrt n\,\eps^{-3})$ gradient evaluations for $\eps$-stationarity when $\eps$ is small, against $\cO(\kappa_2^3\eps^{-4})$ for with-replacement SGDA. If $\Phi$ is in addition $\mu_1$-PL, the rate becomes $\tO\bigl(\kappa_1^2r^3B/(\mu_1nK^2)\bigr)$ after an exponential transient. The analysis covers minibatches of any size and recovers full-batch GDA at batch size $n$. The paper also gives a lower bound for full-batch simultaneous GDA with a fixed stepsize ratio, which matches the primal-PL--PL upper bound at batch size $n$; no \RR-specific lower bound in $(n,K)$ is known for the nonconvex--PL class.

\paragraph{Nonconvex--concave.}
\citet{trandinh2024minimax} develop shuffling methods for nonconvex--linear and nonconvex--strongly concave problems, using a shuffled estimator of the hypergradient in the first case and semi- or full-shuffling schemes in the second; their oracle complexities are the best known for shuffling methods in these classes. Convex--concave problems without further structure are discussed with monotone VIs in Section~\ref{sec:vi-monotone}.

\newpage
\section{Variational inequalities}
\label{sec:vi}
The unconstrained finite-sum variational inequality asks for $z_\star$ with $F(z_\star)=0$, $F=\frac1n\sum_iF_i$, each $F_i$ being $L_i$-Lipschitz with $L=\max_iL_i$. $F$ is monotone if $\ip{F(z)-F(w)}{z-w}\ge0$ and $\mu$-strongly monotone if the right-hand side is $\mu\|z-w\|^2$. GDA diverges on bilinear games (for $\min_x\max_y xy$ each step multiplies $\|z\|^2$ by $1+\eta^2$), so the base method is extragradient. The \emph{same-sample} stochastic extragradient with reshuffling (SEG-\RR) of \citet{emmanouilidis2024seg} is
\begin{equation}\label{eq:segrr}
\bar z_{k,i}=z_{k,i}-\gamma_2F_{\pi_k(i+1)}(z_{k,i}),\qquad z_{k,i+1}=z_{k,i}-\gamma_1F_{\pi_k(i+1)}(\bar z_{k,i}),
\end{equation}
with the same component used in the extrapolation and the update. With-replacement same-sample SEG attains $\tO(1/(nK))$ under strong monotonicity \citep{gorbunov2022seg}.

\begin{table}[h]
\centering\footnotesize
\caption{Variational inequalities. $d^2=\E\|z_K-z_\star\|^2$ (or squared distance to the solution set).}\label{tab:vi}
\begin{tabularx}{\textwidth}{@{}P{1.3in}P{1.35in}P{2.55in}Y@{}}
\toprule
Source & Method, class & Bound & Type\\
\midrule
\citet{emmanouilidis2024seg}, Thm.~2.1 & SEG-\RR; strongly monotone & $\tO\bigl(e^{-\mu^2K/L^2}+\frac{1}{nK^2}\bigr)$, $d^2$ & \UB\\
\citet{chae2024segffa}, Thm.~5.6 & SEG-\RR; strongly monotone, Lipschitz Hessians & $\Omega\bigl(\frac{L\sigma^2}{\mu^3nK^3}\bigr)$ if $K>\kappa$; $\Omega\bigl(\frac{\sigma^2}{L\mu nK}\bigr)$ if $K\le\kappa$ & \LB\\
\citet{chae2024segffa}, Thm.~5.5, F.5 & SEG-FFA; SEG-FF; strongly monotone, Lipschitz Hessians & $\tO\bigl(\frac{1}{nK^4}\bigr)$; $\tO\bigl(\frac{1}{nK^2}\bigr)$, $d^2$ & \UB\\
\citet{medyakov2025vi}, Thm.~1 & EG-\RR/\SO{} with prox; $F_i$ strongly monotone & $(1-\frac{\gamma\mu}{2})^{nK}D^2+\frac{256\gamma n^2\sigsq}{\mu}$, $\gamma\le\min\{\frac{1}{2\mu n},\frac{1}{6L}\}$ & \UB\\
\citet{medyakov2025vi}, Thm.~2 & variance-reduced EG-\RR/\SO & linear; $\cO\bigl(n\frac{L^2}{\mu^2}\log\frac1\eps\bigr)$ oracle calls & \UB\\
\citet{emmanouilidis2024seg}, Thm.~2.2 & SEG-\RR; affine, monotone components & $\tO\bigl(\text{exponential}+\frac{1}{nK^2}\bigr)$, distance to solution set & \UB\\
\citet{chae2024segffa}, Thm.~4.1 & SEG-\RR, SEG-FF, same-sample SEG; monotone, non-monotone components & divergence on an $n=2$ instance for all stepsizes & \LB\\
\citet{chae2024segffa}, Thm.~5.4 & SEG-FFA; (star-)monotone, Lipschitz Hessians & $\cO\bigl(\frac{\log^2K}{K^{1/3}}\bigr)$, $\min_k\E\|F(z_k)\|^2$ & \UB\\
\citet{emmanouilidis2026extrap} & SGD-\RR{} + Richardson--Romberg; quasi-strongly monotone, constant $\gamma$ & MSE $\cO(\gamma^2)$; bias $\cO(\gamma^3)$ & \UB\\
\bottomrule
\end{tabularx}
\end{table}

\subsection{Strongly monotone operators}
\begin{theorem}[\citet{emmanouilidis2024seg}, Theorem~2.1]\label{thm:seg-sm}
Let $F$ be $\mu$-strongly monotone and each $F_i$ be $L_i$-Lipschitz. No bounded-variance assumption is made. For SEG-\RR{} with $\gamma_2=2\gamma_1$ and
$\gamma_1\le\mu/\bigl(10L^2\sqrt{10n^2+2n+54}\bigr)$,
\[
\E\|z_K-z_\star\|^2\le\Bigl(1-\frac{\gamma_1n\mu}{4}\Bigr)^K\|z_0-z_\star\|^2+\frac{96L^2}{\mu^2}\bigl[(25+n)\gamma_1^2+\gamma_2^2\bigr]\sigsq .
\]
With $\gamma_1=\min\bigl\{\mu/(10L^2\sqrt{10n^2+2n+54}),\ 4\log(n^{1/2}K)/(\mu nK)\bigr\}$ this gives $\tO\bigl(e^{-\mu^2K/L^2}+1/(nK^2)\bigr)$, and the second term dominates for $K\gtrsim\kappa^2\log(nK^2)$.
\end{theorem}
The neighbourhood is of order $n\gamma^2$ where same-sample SEG with replacement has order $\gamma$; this is the source of the improvement from $1/(nK)$ to $1/(nK^2)$. The rate matches GDA-\RR{} (Theorem~\ref{thm:das}) up to constants, but SEG-\RR{} also handles affine problems where GDA fails. \citet{medyakov2025vi} analyze a different extragradient scheme with reshuffling and a proximal step for a regularizer, under strong monotonicity of every $F_i$; its neighbourhood is of order $\gamma n^2\sigsq/\mu$, giving $\tO\bigl(n+\kappa+n^2\sigsq/(\mu^2\eps)\bigr)$ oracle calls, which is weaker than Theorem~\ref{thm:seg-sm} in the stochastic term but allows $\gamma\lesssim1/L$ and constraints. Their variance-reduced variant converges linearly with $\cO(n\kappa^2\log(1/\eps))$ oracle calls, above the $\tO(n+\sqrt n\kappa)$ of with-replacement variance-reduced extragradient.

\paragraph{Lower bounds.}
The only lower bound for SEG-\RR{} is that of \citet[Thm.~5.6]{chae2024segffa}, stated in Section~\ref{sec:minmax}: $\Omega(L\sigma^2/(\mu^3nK^3))$ for $K>\kappa$ and $\Omega(\sigma^2/(L\mu nK))$ for $K\le\kappa$, on instances with Lipschitz Hessians. It leaves a gap of a factor $K$ to Theorem~\ref{thm:seg-sm}. The minimization bound $\Omega(1/(nK^2))$ does not transfer automatically, because SEG-\RR{} applied to a minimization problem is not SGD-\RR. Two questions are therefore open: whether SEG-\RR{} attains $1/(nK^3)$ under Lipschitz Hessians, and whether $1/(nK^2)$ is tight without them. The small-epoch bound shows that, as in minimization, SEG-\RR{} cannot beat the with-replacement rate for $K\le\kappa$; the upper bound of Theorem~\ref{thm:seg-sm} needs $K\gtrsim\kappa^2$, so the range $\kappa\lesssim K\lesssim\kappa^2$ is also open.

\subsection{Affine operators}
\label{sec:vi-affine}
Let $F_i(z)=Q_iz+b_i$ with each $F_i$ monotone, $Q=\frac1n\sum_iQ_i$, and $\lambda^+_{\min}$ the smallest positive eigenvalue parameter of $Q$ defined in the source. \citet[Thm.~2.2]{emmanouilidis2024seg} prove that SEG-\RR{} with $\gamma_2=4\gamma_1$ and $\gamma_1\le\lambda^+_{\min}/(2\sqrt{120n}\,L^2)$ converges linearly in distance to the solution set up to a neighbourhood of order $\gamma_1^2+\gamma_2^2$, and with a horizon-dependent stepsize attains $\tO(1/(nK^2))$ after an exponential transient. With-replacement SEG has a neighbourhood of order $\gamma_1+\gamma_2$ and rate $\tO(1/(nK))$. This class contains bilinear games, on which GDA-\RR{} diverges. No lower bound specific to this class is known.

\subsection{Monotone operators}
\label{sec:vi-monotone}
Dropping strong monotonicity changes the picture qualitatively: a better sampling law is no longer enough, and plain shuffling can fail to converge at all.

\paragraph{Shuffling alone does not suffice.}
\citet[Thm.~4.1]{chae2024segffa} exhibit the two-component problem
\[
\mathcal L_1(x,y)=-\tfrac L4x^2+\tfrac L2xy-\tfrac L4y^2,\qquad
\mathcal L_2(x,y)=\tfrac L4x^2+\tfrac L2xy+\tfrac L4y^2,\qquad
\mathcal L=\tfrac12(\mathcal L_1+\mathcal L_2)=\tfrac L2xy,
\]
on which same-sample SEG with replacement, SEG-\RR{} and SEG with flip-flop shuffling all diverge in expectation for every choice of positive stepsizes. The average operator is monotone and $\sigsq=0$, so the failure is not caused by sampling noise; it is caused by the components, whose symmetric parts are $\pm\operatorname{diag}(L/2,-L/2)$ and which are therefore not monotone individually. The instance is thus outside the affine class of Section~\ref{sec:vi-affine}, where every $F_i$ is assumed monotone and SEG-\RR{} converges. Whether individual monotonicity is enough to restore convergence of plain SEG-\RR, and at what rate, is open.

\paragraph{Anchoring restores convergence.}
SEG-FFA combines flip-flop shuffling with an anchoring step, so that each epoch reproduces a deterministic extragradient step up to a third-order error in the stepsize (their Prop.~5.3). For (star-)monotone $F$ with Lipschitz Hessians and a relative variance bound, \citet[Thm.~5.4]{chae2024segffa} prove
\[
\min_{k\le K}\E\|F(z_k)\|^2=\cO\Bigl(\frac{\log^2K}{K^{1/3}}\Bigr),
\]
with decreasing stepsizes $\gamma_k\asymp k^{-1/3}/\log k$. This rate applies directly to merely monotone finite-sum VIs, without regularization. Notably it carries no factor of $n$: unlike the strongly monotone case, no gain from the finite-sum structure has been demonstrated here, and no lower bound is known.

\paragraph{Regularization.}
Strongly monotone guarantees can also be transferred to the monotone case by adding a small quadratic regularizer of size $\mu\sim\eps/D$. \citet{medyakov2025vi} obtain $\tO(n+L/\eps+n^2/\eps^3)$ oracle calls in this way for their extragradient scheme with reshuffling, and $\tO(nL^2/\eps^2)$ for its variance-reduced variant. The $n^2/\eps^3$ term is the regularized image of the $n^2\sigsq/(\mu^2\eps)$ term of their strongly monotone bound, and is worse in $n$ than the $1/\eps^2$ of with-replacement mirror-prox \citep{nemirovski2004prox}; the comparison should therefore be read as establishing feasibility rather than an advantage.

\subsection{Constant stepsizes, bias and extrapolation}
For a fixed stepsize the iterates converge to a stationary distribution, and one can ask about its mean-square error and its bias separately. \citet{emmanouilidis2026extrap} study this for finite-sum VIs under $\lambda$-weak $\mu$-quasi-strong monotonicity, $\ip{F(z)}{z-z_\star}\ge\mu\|z-z_\star\|^2-\lambda$, with Lipschitz components and bounded fourth moments at $z_\star$. For SGD-\RR{} the epoch-level iterates form a Markov chain with a unique stationary distribution, geometric convergence in total variation, a law of large numbers and a central limit theorem; the mean-square error is of order $n\gamma^2L^2\sigsq/\mu^2$, against $\cO(\gamma)$ with replacement, but the bias remains $\cO(\gamma)$. Combining reshuffling with Richardson--Romberg extrapolation over stepsizes $\gamma$ and $2\gamma$ gives bias $\cO(\gamma^3)$ while keeping the $\cO(\gamma^2)$ mean-square error (for $\lambda=0$); extrapolation alone with replacement gives bias $\cO(\gamma^{3/2})$. The with-replacement theory is in \citet{vlatakis2024stochastic}. No lower bounds on the bias of reshuffled methods are known.

\newpage
\section{Lower bounds}
\label{sec:lower}
Table~\ref{tab:lb} collects every lower bound quoted in this survey. Three features of this literature should be kept in mind when reading it.

\paragraph{The bounds are algorithm-specific.}
Each bound is proved for a named method (SGD-\RR, local \RR, ProxRR, GDA-\RR, SEG-\RR) with a constant stepsize, on an explicit low-dimensional instance. None is an oracle lower bound over all algorithms that access the components in a shuffled order. This is why changing the algorithm can beat them: GraB and flip-flop in minimization, synchronized shuffling in the distributed setting, SEG-FFA in min--max problems.

\paragraph{Stepsize and output restrictions differ.}
Bounds for the last iterate usually hold for every constant stepsize. Bounds for averaged iterates require $\eta\lesssim1/(nL)$ \citep{cha2023lower}, a range that the large-stepsize upper bounds of 2026 have left behind. Bounds for decreasing or epoch-dependent stepsize schedules are not available in most settings; the upper bounds that avoid an epoch threshold \citep{ahn2020sgd,li2026prefix} use such schedules.

\paragraph{There are two regimes in $K$.}
Wherever a small-epoch lower bound exists (minimization, minibatch and local \RR, GDA-\RR, SEG-\RR) it equals the with-replacement rate for $K\lesssim\kappa$. The benefit of reshuffling is a large-epoch phenomenon in the worst case, in every setting where the question has been answered.

{\footnotesize
\setlength{\tabcolsep}{4pt}
\setlength{\LTcapwidth}{\textwidth}
\begin{longtable}{@{}P{1.05in}P{1.40in}P{1.45in}P{1.05in}P{1.1in}@{}}
\caption{Lower bounds for reshuffling methods. ``Matched by'' gives the upper bound that attains the order, and what remains. Rows are shaded by setting.}\label{tab:lb}\\
\toprule
Setting, class & Method and restrictions & Lower bound & Source & Matched by\\
\midrule
\endfirsthead
\multicolumn{5}{@{}l}{\emph{Table~\ref{tab:lb}, continued}}\\
\toprule
Setting, class & Method and restrictions & Lower bound & Source & Matched by\\
\midrule
\endhead
\bottomrule
\endfoot
\rowcolor{colMin}
Min., quadratic & SGD-\RR, last, any $\eta$ & $\frac{1}{(nK)^2}+\frac{1}{nK^3}$ & \citep{safran2020how} & \citep{ahn2020sgd,rajput2020closing,li2026prefix}; tight\\
\rowcolor{colMin}
Min., quadratic & SGD-\SO{} / \IG, last & $\frac{1}{nK^2}$ / $\frac{1}{K^2}$ & \citep{safran2020how} & \citep{ahn2020sgd,mishchenko2020random}; tight\\
\rowcolor{colMin}
Min., quadratic, with $\kappa$ & SGD-\RR, last, any $\eta$ & $\frac{G^2}{\mu nK}\min\{1,\frac{\kappa}{nK}+\frac{\kappa^2}{K^2}\}$ & \citep{safran2021only} & \citep{safran2021only}, commuting case; tight\\
\rowcolor{colMin}
Min., strongly convex, smooth & SGD-\RR, last, constant $\eta$ & $\frac{1}{nK^2}$ & \citep{rajput2020closing} & \citep{mishchenko2020random,ahn2020sgd}; tight in $(n,K)$\\
\rowcolor{colMin}
Min., strongly convex, convex components & SGD-\RR, last, any $\eta$ & $\frac{L\nu^2}{\mu^2nK^2}$ ($K\gtrsim\kappa$); $\frac{\nu^2}{\mu nK}$ ($K\lesssim\kappa$) & \citep{cha2023lower} & \citep{liu2024last,kim2026phase}; tight up to logs\\
\rowcolor{colMin}
Min., strongly convex & SGD-\RR, weighted avg., $\eta\lesssim\frac1{nL}$ & $\frac{L\nu^2}{\mu^2nK^2}$ ($K\gtrsim\kappa$) & \citep{cha2023lower} & \citep{cha2023lower} tail avg.; tight\\
\rowcolor{colMin}
Min., strongly convex & any permutation SGD, weighted avg. & $\frac{L\nu^2}{\mu^2n^2K^2}$ & \citep{cha2023lower} & GraB \citep{lu2022grab}; gap $\kappa$\\
\rowcolor{colMin}
Min., PL, nonconvex components & any permutation SGD, weighted avg. & $\frac{L^2\nu^2}{\mu^3n^2K^2}$ & \citep{cha2023lower} & GraB \citep{lu2022grab}; tight\\
\rowcolor{colMin}
Min., convex smooth & SGD-\RR, weighted avg., $\eta\lesssim\frac1{nL}$, large $K$ & $\frac{L^{1/3}\nu^{2/3}D^{4/3}}{n^{1/3}K^{2/3}}$ & \citep{cha2023lower} & \citep{mishchenko2020random,liu2026dominates}; tight\\
\rowcolor{colMin}
Min., convex smooth & SGD-\RR{} and SGD, general stepsizes & algorithm-dependent bounds & \citep{liu2026rrconvex} & \citep{liu2026dominates}; nearly sharp\\
\rowcolor{colMin}
Min., convex Lipschitz & SGD-\RR/\SO, suffix avg., $\eta\le\frac{1}{\sqrt{2nK}}$ & $\frac{1}{n^{1/4}K^{3/4}}$ & \citep{koren2022benign} & \citep{liu2025nonsmooth}; tight up to logs\\
\rowcolor{colMin}
Min., nonconvex & --- & none specific to \RR & --- & open\\
\midrule
\rowcolor{colProx}
Composite, strongly convex & ProxRR, last, $\eta\le\frac{1}{2\mu}$ & $\frac{\beta_\star^2}{\mu^2K^2}$ & \citep{li2026prefix} & \citep{mishchenko2022prox,liu2024last,li2026prefix}; tight\\
\rowcolor{colProx}
Composite, Lipschitz Hessian & ProxRR, last, constant $\eta$ & $\frac{\beta_\star^2}{K^2}+\frac{1}{(nK)^2}+\frac{1}{nK^3}$ & \citep{li2026prefix} & \citep{li2026prefix}; tight up to logs\\
\rowcolor{colProx}
Composite, convex / nonconvex & --- & only the $\psi=0$ bounds & --- & open\\
\midrule
\rowcolor{colFed}
Distributed, strongly convex & minibatch \RR, last & $\frac{\nu^2}{\mu MNK^2}$ ($K\gtrsim\kappa$); $\frac{\nu^2}{\mu MNK}$ ($K\lesssim\kappa$) & \citep{yun2022minibatch} & \citep{yun2022minibatch}; gap $\kappa^2$\\
\rowcolor{colFed}
Distributed, strongly convex & local \RR, last & $\frac{1}{\mu}\bigl[\frac{\nu^2}{MNK^2}+\frac{\nu^2B}{N^2K^2}+\frac{\tau^2B^2}{N^2K^2}\bigr]$ & \citep{yun2022minibatch} & \citep{yun2022minibatch}; gap $\kappa^2$\\
\rowcolor{colFed}
Federated, convex / nonconvex; partial participation; compression & --- & none & --- & open\\
\midrule
\rowcolor{colMM}
Min--max, SC--SC & GDA-\RR/\SO, last & $\frac{1}{nK^2}$ (via minimization) & \citep{das2022sampling,rajput2020closing} & \citep{das2022sampling}; tight in $(n,K)$\\
\rowcolor{colMM}
Min--max, SC--SC & GDA with adversarial order / \IG & $\frac{1}{K^2}$ (via minimization) & \citep{das2022sampling,safran2020how} & \citep{das2022sampling}; tight in $K$\\
\rowcolor{colMM}
Min--max / VI, strongly monotone, Lipschitz Hessians & GDA-\RR, SEG-\RR, any constant stepsizes & $\frac{L\sigma^2}{\mu^3nK^3}$ ($K>\kappa$); $\frac{\sigma^2}{L\mu nK}$ ($K\le\kappa$) & \citep{chae2024segffa} & gap $K$ to \citep{das2022sampling,emmanouilidis2024seg}\\
\rowcolor{colMM}
Min--max, two-sided PL & AGDA-\RR & $\frac{1}{nK^2}$ (via minimization) & \citep{das2022sampling} & \citep{das2022sampling}; tight in $(n,K)$\\
\rowcolor{colVI}
VI, monotone & same-sample SEG, SEG-\RR, SEG-FF, any stepsizes & divergence ($\Omega(1)$), non-monotone components & \citep{chae2024segffa} & ---\\
\rowcolor{colVI}
VI, affine; nonconvex--PL; nonconvex--concave & --- & none & --- & open\\
\end{longtable}}

\newpage
\section{Open problems}
\label{sec:open}
The gaps identified in Table~\ref{tab:master} and Table~\ref{tab:lb} translate into the following open questions.

\begin{question}[Nonconvex lower bound]
Is $\Theta\bigl((LB\Delta)^{2/3}/(n^{1/3}K^{2/3})\bigr)$ the worst-case rate of SGD-\RR{} for smooth nonconvex finite sums? No lower bound separating \RR{} from SGD, or showing that $n^{-1/3}K^{-2/3}$ cannot be improved, is known.
\end{question}

\begin{question}[Condition number without component convexity]
For a strongly convex or PL average with nonconvex smooth components, the upper bounds scale as $L^2/\mu^3$ (objective) with threshold $K\gtrsim\kappa$ \citep{ahn2020sgd} or $\kappa^2$ \citep{li2026prefix}, and the lower bound as $L/\mu^2$. The $L^2/\mu^3$ lower bound of \citet{cha2023lower} is for arbitrary permutations at the $1/(n^2K^2)$ scale. Which constant is correct for \RR, and what is the small-epoch rate in this class?
\end{question}

\begin{question}[Large stepsizes beyond smooth convex minimization]
The stepsize range $\eta\lesssim1/L$ and the resulting any-$K$ domination of SGD are proved for unconstrained smooth convex minimization \citep{liu2026dominates,chen2026largesteps}. Do they extend to composite problems (where the splitting error scales with $n\eta$), to strongly convex problems with the sharp $\kappa$ dependence, and to local or federated methods?
\end{question}

\begin{question}[The splitting term in composite problems]
The lower bound $\Omega(\beta_\star^2/K^2)$ holds for one prox per epoch with a constant stepsize \citep{li2026prefix}. Can a method with $\cO(1)$ proximal evaluations per epoch avoid it? What is the corresponding lower bound for convex (not strongly convex) composite problems, where only $\psi=0$ bounds are available?
\end{question}

\begin{question}[Federated learning beyond PL and full participation]
Matching bounds exist only for PL objectives with full participation, equal local data sizes and constant stepsizes \citep{yun2022minibatch}, and they differ by $\kappa^2$. Lower bounds are missing for convex and nonconvex objectives, for partial participation and client sampling without replacement, for compression, and for server-stepsize methods.
\end{question}

\begin{question}[SEG-\RR{} under strong monotonicity]
Is the rate of SEG-\RR{} $\tTh(1/(nK^2))$ for Lipschitz operators, and $\tTh(1/(nK^3))$ when the components have Lipschitz Jacobians? The upper bound of \citet{emmanouilidis2024seg} and the lower bound of \citet{chae2024segffa} differ by a factor $K$, and the upper bound's stepsize restriction $\gamma\lesssim\mu/(nL^2)$ leaves the range $\kappa\lesssim K\lesssim\kappa^2$ uncovered. Can the restriction be relaxed towards $\gamma\lesssim1/(nL)$?
\end{question}

\begin{question}[Monotone variational inequalities]
Plain same-sample SEG-\RR{} diverges on a monotone instance whose components are not monotone \citep{chae2024segffa}. Does it converge, and at what rate, when every $F_i$ is monotone, as in the affine class where reshuffling is known to help? Separately, the $\cO(K^{-1/3})$ rate of SEG-FFA carries no factor of $n$: can a shuffling method provably exploit the finite-sum structure in the merely monotone case, and what is the corresponding lower bound?
\end{question}

\begin{question}[Lower bounds beyond named algorithms]
All lower bounds in Table~\ref{tab:lb} are for specific algorithms with constant stepsizes. Is there an oracle model, for example methods that query each component exactly once per epoch in a uniformly random order, in which a lower bound holds for all algorithms and all stepsize schedules? For minimization, the arbitrary-permutation bounds of \citet{cha2023lower} are a first step; nothing comparable exists for composite, federated, min--max or VI problems.
\end{question}

\begin{question}[Bias of constant-stepsize reshuffling]
The bias of SGD-\RR{} is $\cO(\gamma)$ and extrapolation reduces it to $\cO(\gamma^3)$ under quasi-strong monotonicity \citep{emmanouilidis2026extrap}. Are these orders tight, what is the dependence on $n$, and does the expansion extend to extragradient-type methods?
\end{question}

\section{Conclusion}
For smooth minimization the theory of random reshuffling is close to complete. Under strong convexity the rate is $\tTh(L\sigsq/(\mu^2nK^2))$ for $K\gtrsim\kappa$ and the SGD rate below, improving to $\tTh(1/(nK)^2+1/(nK^3))$ under second-order regularity. Under convexity, \RR{} with any stepsize up to order $1/L$ is never worse than SGD and attains $(L\sigsq D^4/(nK^2))^{1/3}$ for large $K$, which is optimal. For nonsmooth convex problems the suffix-average rate $n^{-1/4}K^{-3/4}$ is optimal up to logarithms. Outside this core the picture is partial. Composite problems are tight in $(n,K)$ including the unavoidable splitting term $\beta_\star^2/K^2$. Distributed methods have matching bounds up to $\kappa^2$ in one setting. Min--max problems inherit tightness in $(n,K)$ from minimization for gradient-type methods. For variational inequalities the strongly monotone rate of SEG-\RR{} has a gap of one power of $K$ to the lower bound, and the monotone case remains largely open. Nonconvex problems, in every setting, have no reshuffling-specific lower bounds.

\newpage
\bibliographystyle{plainnat}
\bibliography{references}

\begin{thebibliography}{55}
\providecommand{\natexlab}[1]{#1}
\providecommand{\url}[1]{\texttt{#1}}
\expandafter\ifx\csname urlstyle\endcsname\relax
  \providecommand{\doi}[1]{doi: #1}\else
  \providecommand{\doi}{doi: \begingroup \urlstyle{rm}\Url}\fi

\bibitem[Ahn et~al.(2020)Ahn, Yun, and Sra]{ahn2020sgd}
Kwangjun Ahn, Chulhee Yun, and Suvrit Sra.
\newblock {SGD} with shuffling: Optimal rates without component convexity and
  large epoch requirements.
\newblock In \emph{Advances in Neural Information Processing Systems},
  volume~33, 2020.
\newblock URL
  \url{https://papers.nips.cc/paper/2020/hash/cb8acb1dc9821bf74e6ca9068032d623-Abstract.html}.

\bibitem[Beznosikov and Tak{\'a}{\v{c}}(2021)]{beznosikov2021sarah}
Aleksandr Beznosikov and Martin Tak{\'a}{\v{c}}.
\newblock Random-reshuffled {SARAH} does not need full gradient computations,
  2021.
\newblock Preprint, arXiv:2111.13322.

\bibitem[Cai and Diakonikolas(2025)]{cai2025forgetting}
Xufeng Cai and Jelena Diakonikolas.
\newblock Last iterate convergence of incremental methods as a model of
  forgetting.
\newblock In \emph{International Conference on Learning Representations}, 2025.

\bibitem[Cai et~al.(2024)Cai, Lin, and Diakonikolas]{cai2024primal}
Xufeng Cai, Cheuk~Yin Lin, and Jelena Diakonikolas.
\newblock Tighter convergence bounds for shuffled {SGD} via primal-dual
  perspective.
\newblock In \emph{Advances in Neural Information Processing Systems},
  volume~37, 2024.

\bibitem[Cha et~al.(2023)Cha, Lee, and Yun]{cha2023lower}
Jaeyoung Cha, Jaewook Lee, and Chulhee Yun.
\newblock Tighter lower bounds for shuffling {SGD}: Random permutations and
  beyond.
\newblock In \emph{International Conference on Machine Learning}, volume 202 of
  \emph{Proceedings of Machine Learning Research}, pages 3855--3912, 2023.
\newblock URL \url{https://proceedings.mlr.press/v202/cha23a.html}.

\bibitem[Chae et~al.(2024)Chae, Yun, and Kim]{chae2024segffa}
Jiseok Chae, Chulhee Yun, and Donghwan Kim.
\newblock Stochastic extragradient with flip-flop shuffling \& anchoring:
  Provable improvements.
\newblock In \emph{Advances in Neural Information Processing Systems},
  volume~37, 2024.
\newblock arXiv:2501.00511.

\bibitem[Chen and Zhang(2026)]{chen2026largesteps}
Zijun Chen and Zihan Zhang.
\newblock Large-step last-iterate convergence of random-reshuffling stochastic
  gradient descent, 2026.
\newblock URL \url{https://arxiv.org/abs/2610.19444}.
\newblock Preprint, arXiv:2610.19444.

\bibitem[Cho and Yun(2023)]{cho2023sgda}
Hanseul Cho and Chulhee Yun.
\newblock {SGDA} with shuffling: Faster convergence for nonconvex-{P}{\l}
  minimax optimization.
\newblock In \emph{International Conference on Learning Representations}, 2023.
\newblock arXiv:2210.05995.

\bibitem[Cho et~al.(2023)Cho, Sharma, Joshi, Xu, Kale, and
  Zhang]{cho2023cyclic}
Yae~Jee Cho, Pranay Sharma, Gauri Joshi, Zheng Xu, Satyen Kale, and Tong Zhang.
\newblock On the convergence of federated averaging with cyclic client
  participation.
\newblock In \emph{International Conference on Machine Learning}, volume 202 of
  \emph{Proceedings of Machine Learning Research}, 2023.
\newblock arXiv:2302.03109.

\bibitem[Das et~al.(2022)Das, Sch{\"o}lkopf, and Muehlebach]{das2022sampling}
Aniket Das, Bernhard Sch{\"o}lkopf, and Michael Muehlebach.
\newblock Sampling without replacement leads to faster rates in finite-sum
  minimax optimization.
\newblock In \emph{Advances in Neural Information Processing Systems},
  volume~35, 2022.
\newblock arXiv:2206.02953.

\bibitem[Emmanouilidis et~al.(2024)Emmanouilidis, Vidal, and
  Loizou]{emmanouilidis2024seg}
Konstantinos Emmanouilidis, Ren{\'e} Vidal, and Nicolas Loizou.
\newblock Stochastic extragradient with random reshuffling: Improved
  convergence for variational inequalities.
\newblock In \emph{International Conference on Artificial Intelligence and
  Statistics}, volume 238 of \emph{Proceedings of Machine Learning Research},
  pages 3682--3690, 2024.
\newblock URL \url{https://proceedings.mlr.press/v238/emmanouilidis24a.html}.
\newblock arXiv:2403.07148.

\bibitem[Emmanouilidis et~al.(2026)Emmanouilidis, Vlatakis-Gkaragkounis, and
  Vidal]{emmanouilidis2026extrap}
Konstantinos Emmanouilidis, Emmanouil-Vasileios Vlatakis-Gkaragkounis, and
  Ren{\'e} Vidal.
\newblock Shuffling the data, stretching the step-size: Sharper bias in
  constant step-size {SGD}.
\newblock In \emph{International Conference on Learning Representations}, 2026.
\newblock arXiv:2604.10373.

\bibitem[Fang et~al.(2018)Fang, Li, Lin, and Zhang]{fang2018spider}
Cong Fang, Chris~Junchi Li, Zhouchen Lin, and Tong Zhang.
\newblock {SPIDER}: Near-optimal non-convex optimization via stochastic
  path-integrated differential estimator.
\newblock In \emph{Advances in Neural Information Processing Systems},
  volume~31, 2018.

\bibitem[Gorbunov et~al.(2022)Gorbunov, Berard, Gidel, and
  Loizou]{gorbunov2022seg}
Eduard Gorbunov, Hugo Berard, Gauthier Gidel, and Nicolas Loizou.
\newblock Stochastic extragradient: General analysis and improved rates.
\newblock In \emph{International Conference on Artificial Intelligence and
  Statistics}, volume 151 of \emph{Proceedings of Machine Learning Research},
  2022.

\bibitem[G{\"u}rb{\"u}zbalaban et~al.(2021)G{\"u}rb{\"u}zbalaban, Ozdaglar, and
  Parrilo]{gurbuzbalaban2021why}
Mert G{\"u}rb{\"u}zbalaban, Asuman Ozdaglar, and Pablo~A. Parrilo.
\newblock Why random reshuffling beats stochastic gradient descent.
\newblock \emph{Mathematical Programming}, 186:\penalty0 49--84, 2021.
\newblock \doi{10.1007/s10107-019-01440-w}.

\bibitem[HaoChen and Sra(2019)]{haochen2019random}
Jeff~Z. HaoChen and Suvrit Sra.
\newblock Random shuffling beats {SGD} after finite epochs.
\newblock In \emph{International Conference on Machine Learning}, volume~97 of
  \emph{Proceedings of Machine Learning Research}, pages 2624--2633, 2019.
\newblock URL \url{https://proceedings.mlr.press/v97/haochen19a.html}.

\bibitem[He et~al.(2025)He, Yu, Chen, and Huang]{he2025beyond}
Qi~He, Peiran Yu, Ziyi Chen, and Heng Huang.
\newblock Revisiting convergence: Shuffling complexity beyond {L}ipschitz
  smoothness.
\newblock In \emph{International Conference on Machine Learning}, volume 267 of
  \emph{Proceedings of Machine Learning Research}, 2025.
\newblock arXiv:2507.08913.

\bibitem[Horv{\'a}th et~al.(2023)Horv{\'a}th, Sanjabi, Xiao, Richt{\'a}rik, and
  Rabbat]{horvath2023fedshuffle}
Samuel Horv{\'a}th, Maziar Sanjabi, Lin Xiao, Peter Richt{\'a}rik, and Michael
  Rabbat.
\newblock {FedShuffle}: Recipes for better use of local work in federated
  learning.
\newblock \emph{Transactions on Machine Learning Research}, 2023.
\newblock arXiv:2204.13169.

\bibitem[Huang et~al.(2023)Huang, Li, Milzarek, Pu, and Qiu]{huang2023drr}
Kun Huang, Xiao Li, Andre Milzarek, Shi Pu, and Junwen Qiu.
\newblock Distributed random reshuffling over networks.
\newblock \emph{IEEE Transactions on Signal Processing}, 71, 2023.
\newblock arXiv:2112.15287.

\bibitem[Kim et~al.(2025)Kim, Cha, and Yun]{kim2025incremental}
Yujun Kim, Jaeyoung Cha, and Chulhee Yun.
\newblock Incremental gradient descent with small epoch counts is surprisingly
  slow on ill-conditioned problems, 2025.
\newblock Preprint, arXiv:2506.04126.

\bibitem[Kim et~al.(2026)Kim, Cha, and Yun]{kim2026phase}
Yujun Kim, Jaeyoung Cha, and Chulhee Yun.
\newblock The phase transition in random reshuffling: Tight rates under strong
  convexity, 2026.
\newblock URL \url{https://openreview.net/forum?id=3nlCMybDRU}.
\newblock OPT 2026: Optimization for Machine Learning (NeurIPS 2026 workshop).

\bibitem[Koren et~al.(2022)Koren, Livni, Mansour, and Sherman]{koren2022benign}
Tomer Koren, Roi Livni, Yishay Mansour, and Uri Sherman.
\newblock Benign underfitting of stochastic gradient descent.
\newblock In \emph{Advances in Neural Information Processing Systems},
  volume~35, 2022.
\newblock arXiv:2202.13361.

\bibitem[Li(2026)]{li2026prefix}
Jiaxiang Li.
\newblock Centered permutation prefixes for {SGD} with random reshuffling:
  Sharp rates, {H}{\"o}lder geometry, and composite proximal extensions, 2026.
\newblock URL \url{https://arxiv.org/abs/2609.04578}.
\newblock Preprint, arXiv:2609.04578.

\bibitem[Li et~al.(2023)Li, Milzarek, and Qiu]{li2023kl}
Xiao Li, Andre Milzarek, and Junwen Qiu.
\newblock Convergence of random reshuffling under the {K}urdyka--{\l}ojasiewicz
  inequality.
\newblock \emph{SIAM Journal on Optimization}, 33\penalty0 (2), 2023.
\newblock \doi{10.1137/21M1468048}.

\bibitem[Liu et~al.(2026)Liu, Guo, and Han]{liuguohan2026shadow}
Hai Liu, Tiande Guo, and Congying Han.
\newblock A shadow sequence technique for last-iterate convergence analysis of
  the random reshuffling method: Relaxed stepsize conditions and beyond, 2026.
\newblock URL \url{https://arxiv.org/abs/2610.29166}.
\newblock Preprint, arXiv:2610.29166.

\bibitem[Liu(2026{\natexlab{a}})]{liu2026dominates}
Zijian Liu.
\newblock Random reshuffling dominates stochastic gradient descent.
\newblock In \emph{Conference on Learning Theory}, volume 336 of
  \emph{Proceedings of Machine Learning Research}, pages 4859--4882,
  2026{\natexlab{a}}.
\newblock URL \url{https://proceedings.mlr.press/v336/liu26d.html}.
\newblock arXiv:2606.32005.

\bibitem[Liu(2026{\natexlab{b}})]{liu2026rrconvex}
Zijian Liu.
\newblock Random reshuffling for smooth convex optimization: Dominates
  stochastic gradient descent, 2026{\natexlab{b}}.
\newblock URL \url{https://arxiv.org/abs/2611.07406}.
\newblock Preprint, arXiv:2611.07406 (also Optimization Online, September
  2026).

\bibitem[Liu and Zhou(2024)]{liu2024last}
Zijian Liu and Zhengyuan Zhou.
\newblock On the last-iterate convergence of shuffling gradient methods.
\newblock In \emph{International Conference on Machine Learning}, volume 235 of
  \emph{Proceedings of Machine Learning Research}, pages 32471--32508, 2024.
\newblock URL \url{https://proceedings.mlr.press/v235/liu24cg.html}.

\bibitem[Liu and Zhou(2025)]{liu2025nonsmooth}
Zijian Liu and Zhengyuan Zhou.
\newblock Improved last-iterate convergence of shuffling gradient methods for
  nonsmooth convex optimization.
\newblock In \emph{International Conference on Machine Learning}, volume 267 of
  \emph{Proceedings of Machine Learning Research}, 2025.
\newblock URL \url{https://proceedings.mlr.press/v267/liu25ct.html}.

\bibitem[Lu et~al.(2022)Lu, Guo, and De~Sa]{lu2022grab}
Yucheng Lu, Wentao Guo, and Christopher De~Sa.
\newblock {GraB}: Finding provably better data permutations than random
  reshuffling.
\newblock In \emph{Advances in Neural Information Processing Systems},
  volume~35, 2022.

\bibitem[Malinovsky and Richt{\'a}rik(2022)]{malinovsky2022fedcompress}
Grigory Malinovsky and Peter Richt{\'a}rik.
\newblock Federated random reshuffling with compression and variance reduction,
  2022.
\newblock Preprint, arXiv:2205.03914.

\bibitem[Malinovsky et~al.(2022)Malinovsky, Mishchenko, and
  Richt{\'a}rik]{malinovsky2022server}
Grigory Malinovsky, Konstantin Mishchenko, and Peter Richt{\'a}rik.
\newblock Server-side stepsizes and sampling without replacement provably help
  in federated optimization, 2022.
\newblock Preprint, arXiv:2201.11066.

\bibitem[Malinovsky et~al.(2023)Malinovsky, Sailanbayev, and
  Richt{\'a}rik]{malinovsky2023variance}
Grigory Malinovsky, Alibek Sailanbayev, and Peter Richt{\'a}rik.
\newblock Random reshuffling with variance reduction: New analysis and better
  rates.
\newblock In \emph{Conference on Uncertainty in Artificial Intelligence},
  volume 216 of \emph{Proceedings of Machine Learning Research}, pages
  1347--1357, 2023.
\newblock URL \url{https://proceedings.mlr.press/v216/malinovsky23a.html}.

\bibitem[Medyakov et~al.(2025)Medyakov, Molodtsov, Evseev, Petrov, and
  Beznosikov]{medyakov2025vi}
Daniil Medyakov, Gleb Molodtsov, Grigoriy Evseev, Egor Petrov, and Aleksandr
  Beznosikov.
\newblock Shuffling heuristic in variational inequalities: Establishing new
  convergence guarantees, 2025.
\newblock Preprint, arXiv:2509.04133.

\bibitem[Mishchenko et~al.(2020)Mishchenko, Khaled, and
  Richt{\'a}rik]{mishchenko2020random}
Konstantin Mishchenko, Ahmed Khaled, and Peter Richt{\'a}rik.
\newblock Random reshuffling: Simple analysis with vast improvements.
\newblock In \emph{Advances in Neural Information Processing Systems},
  volume~33, pages 17309--17320, 2020.

\bibitem[Mishchenko et~al.(2022)Mishchenko, Khaled, and
  Richt{\'a}rik]{mishchenko2022prox}
Konstantin Mishchenko, Ahmed Khaled, and Peter Richt{\'a}rik.
\newblock Proximal and federated random reshuffling.
\newblock In \emph{International Conference on Machine Learning}, volume 162 of
  \emph{Proceedings of Machine Learning Research}, pages 15718--15749, 2022.
\newblock URL \url{https://proceedings.mlr.press/v162/mishchenko22a.html}.
\newblock arXiv:2102.06704.

\bibitem[Nagaraj et~al.(2019)Nagaraj, Jain, and Netrapalli]{nagaraj2019sgd}
Dheeraj Nagaraj, Prateek Jain, and Praneeth Netrapalli.
\newblock {SGD} without replacement: Sharper rates for general smooth convex
  functions.
\newblock In \emph{International Conference on Machine Learning}, volume~97 of
  \emph{Proceedings of Machine Learning Research}, pages 4703--4711, 2019.
\newblock URL \url{https://proceedings.mlr.press/v97/nagaraj19a.html}.

\bibitem[Nedi{\'c} and Bertsekas(2001)]{nedic2001incremental}
Angelia Nedi{\'c} and Dimitri~P. Bertsekas.
\newblock Incremental subgradient methods for nondifferentiable optimization.
\newblock \emph{SIAM Journal on Optimization}, 12\penalty0 (1):\penalty0
  109--138, 2001.

\bibitem[Nemirovski(2004)]{nemirovski2004prox}
Arkadi Nemirovski.
\newblock Prox-method with rate of convergence {O}(1/t) for variational
  inequalities with {L}ipschitz continuous monotone operators and smooth
  convex-concave saddle point problems.
\newblock \emph{SIAM Journal on Optimization}, 15\penalty0 (1):\penalty0
  229--251, 2004.

\bibitem[Nguyen et~al.(2021)Nguyen, Tran-Dinh, Phan, Nguyen, and van
  Dijk]{nguyen2021unified}
Lam~M. Nguyen, Quoc Tran-Dinh, Dzung~T. Phan, Phuong~Ha Nguyen, and Marten van
  Dijk.
\newblock A unified convergence analysis for shuffling-type gradient methods.
\newblock \emph{Journal of Machine Learning Research}, 22\penalty0
  (207):\penalty0 1--44, 2021.
\newblock URL \url{https://www.jmlr.org/papers/v22/20-1238.html}.

\bibitem[Qiu et~al.(2025)Qiu, Li, and Milzarek]{qiu2025normal}
Junwen Qiu, Xiao Li, and Andre Milzarek.
\newblock A new random reshuffling method for nonsmooth nonconvex finite-sum
  optimization.
\newblock \emph{Journal of Machine Learning Research}, 26\penalty0
  (191):\penalty0 1--46, 2025.
\newblock URL \url{https://www.jmlr.org/papers/v26/24-0891.html}.

\bibitem[Rajput et~al.(2020)Rajput, Gupta, and
  Papailiopoulos]{rajput2020closing}
Shashank Rajput, Anant Gupta, and Dimitris Papailiopoulos.
\newblock Closing the convergence gap of {SGD} without replacement.
\newblock In \emph{International Conference on Machine Learning}, volume 119 of
  \emph{Proceedings of Machine Learning Research}, pages 7964--7973, 2020.
\newblock URL \url{https://proceedings.mlr.press/v119/rajput20a.html}.

\bibitem[Rajput et~al.(2022)Rajput, Lee, and
  Papailiopoulos]{rajput2022permutation}
Shashank Rajput, Kangwook Lee, and Dimitris Papailiopoulos.
\newblock Permutation-based {SGD}: Is random optimal?
\newblock In \emph{International Conference on Learning Representations}, 2022.

\bibitem[Recht and R{\'e}(2012)]{recht2012noncomm}
Benjamin Recht and Christopher R{\'e}.
\newblock Toward a noncommutative arithmetic-geometric mean inequality:
  Conjectures, case-studies, and consequences.
\newblock In \emph{Conference on Learning Theory}, volume~23 of
  \emph{Proceedings of Machine Learning Research}, pages 11.1--11.24, 2012.

\bibitem[Robbins and Monro(1951)]{robbins1951stochastic}
Herbert Robbins and Sutton Monro.
\newblock A stochastic approximation method.
\newblock \emph{The Annals of Mathematical Statistics}, 22\penalty0
  (3):\penalty0 400--407, 1951.

\bibitem[Sadiev et~al.(2024)Sadiev, Malinovsky, Gorbunov, Sokolov, Khaled,
  Burlachenko, and Richt{\'a}rik]{sadiev2024compress}
Abdurakhmon Sadiev, Grigory Malinovsky, Eduard Gorbunov, Igor Sokolov, Ahmed
  Khaled, Konstantin Burlachenko, and Peter Richt{\'a}rik.
\newblock Don't compress gradients in random reshuffling: Compress gradient
  differences.
\newblock In \emph{Advances in Neural Information Processing Systems},
  volume~37, 2024.
\newblock arXiv:2206.07021.

\bibitem[Safran and Shamir(2020)]{safran2020how}
Itay Safran and Ohad Shamir.
\newblock How good is {SGD} with random shuffling?
\newblock In \emph{Conference on Learning Theory}, volume 125 of
  \emph{Proceedings of Machine Learning Research}, pages 3250--3284, 2020.
\newblock URL \url{https://proceedings.mlr.press/v125/safran20a.html}.

\bibitem[Safran and Shamir(2021)]{safran2021only}
Itay Safran and Ohad Shamir.
\newblock Random shuffling beats {SGD} only after many epochs on
  ill-conditioned problems.
\newblock In \emph{Advances in Neural Information Processing Systems},
  volume~34, 2021.
\newblock URL
  \url{https://proceedings.neurips.cc/paper/2021/hash/803ef56843860e4a48fc4cdb3065e8ce-Abstract.html}.

\bibitem[Shamir(2016)]{shamir2016without}
Ohad Shamir.
\newblock Without-replacement sampling for stochastic gradient methods.
\newblock In \emph{Advances in Neural Information Processing Systems},
  volume~29, 2016.

\bibitem[Tran et~al.(2021)Tran, Nguyen, and Tran-Dinh]{tran2021momentum}
Trang~H. Tran, Lam~M. Nguyen, and Quoc Tran-Dinh.
\newblock {SMG}: A shuffling gradient-based method with momentum.
\newblock In \emph{International Conference on Machine Learning}, volume 139 of
  \emph{Proceedings of Machine Learning Research}, pages 10379--10389, 2021.
\newblock URL \url{https://proceedings.mlr.press/v139/tran21b.html}.

\bibitem[Tran-Dinh et~al.(2024)Tran-Dinh, Tran, and
  Nguyen]{trandinh2024minimax}
Quoc Tran-Dinh, Trang~H. Tran, and Lam~M. Nguyen.
\newblock Shuffling gradient-based methods for nonconvex-concave minimax
  optimization.
\newblock In \emph{Advances in Neural Information Processing Systems},
  volume~37, 2024.
\newblock arXiv:2410.22297.

\bibitem[Vlatakis-Gkaragkounis et~al.(2024)Vlatakis-Gkaragkounis, Giannou,
  Chen, and Xie]{vlatakis2024stochastic}
Emmanouil-Vasileios Vlatakis-Gkaragkounis, Angeliki Giannou, Yudong Chen, and
  Qiaomin Xie.
\newblock Stochastic methods in variational inequalities: Ergodicity, bias and
  refinements.
\newblock In \emph{International Conference on Artificial Intelligence and
  Statistics}, volume 238 of \emph{Proceedings of Machine Learning Research},
  2024.

\bibitem[Wang et~al.(2020)Wang, Liu, Liang, Joshi, and Poor]{wang2020fednova}
Jianyu Wang, Qinghua Liu, Hao Liang, Gauri Joshi, and H.~Vincent Poor.
\newblock Tackling the objective inconsistency problem in heterogeneous
  federated optimization, 2020.
\newblock NeurIPS 2020; arXiv:2007.07481.

\bibitem[Yu and Li(2023)]{yu2023highprob}
Hengxu Yu and Xiao Li.
\newblock High probability guarantees for random reshuffling, 2023.
\newblock URL \url{https://arxiv.org/abs/2311.11841}.
\newblock Preprint, arXiv:2311.11841.

\bibitem[Yun et~al.(2022)Yun, Rajput, and Sra]{yun2022minibatch}
Chulhee Yun, Shashank Rajput, and Suvrit Sra.
\newblock Minibatch vs local {SGD} with shuffling: Tight convergence bounds and
  beyond.
\newblock In \emph{International Conference on Learning Representations}, 2022.
\newblock arXiv:2110.10342.

\end{thebibliography}

\newpage
\appendix\section{Converting between rates and complexities}
\label{app:convert}
The sources quoted in this survey state results either as an error after $K$ epochs or as the number of gradient evaluations $T_\eps=nK$ needed for accuracy $\eps$. The following conversions are used in the tables.
\begin{itemize}[leftmargin=1.5em,itemsep=2pt]
\item \emph{Strongly convex.} A bound $\E\|x_K-x_\star\|^2\le(1-c\,\eta\mu n)^KD^2+C\eta^2n$ with $\eta\le\eta_{\max}$ gives, for $\eta=\min\{\eta_{\max},\log(\cdot)/(c\mu nK)\}$, the rate $\tO\bigl(e^{-c\,\eta_{\max}\mu nK}D^2+C/(\mu^2nK^2)\bigr)$. The exponential term is negligible once $K\gtrsim 1/(\eta_{\max}\mu n)$ up to logarithms: $K\gtrsim\kappa$ if $\eta_{\max}\asymp1/(nL)$ and $K\gtrsim\kappa^2$ if $\eta_{\max}\asymp\mu/(nL^2)$.
\item \emph{Convex.} A bound $D^2/(\eta nK)+C\eta^2n$ with $\eta\le\eta_{\max}$ gives $D^2/(\eta_{\max}nK)+(CD^4/(nK^2))^{1/3}$.
\item \emph{Nonconvex.} A bound $\Delta/(\eta nK)+C\eta^2n$ on $\min_k\E\|\nabla f(x_k)\|^2$ gives $\Delta/(\eta_{\max}nK)+(C\Delta^2/(nK^2))^{1/3}$; reaching $\E\|\nabla f\|^2\le\eps^2$ then costs $nK=\cO(\Delta/(\eta_{\max}\eps^2)+\sqrt{nC}\,\Delta/\eps^3)$.
\end{itemize}
\end{document}